\documentclass[preprint,3p,times]{elsarticle}

\makeatletter
\def\ps@pprintTitle{%
	\let\@oddhead\@empty
	\let\@evenhead\@empty
	\def\@oddfoot{}%
	\let\@evenfoot\@oddfoot
}
\makeatother

\usepackage[utf8]{inputenc}
\usepackage{amssymb}
\usepackage{amsmath}
\usepackage{graphicx}%
\usepackage{multirow}%
\usepackage{amsfonts,stmaryrd}%
\usepackage{amsthm}%
\usepackage{mathrsfs}%
\usepackage[title]{appendix}%
\usepackage{xcolor}%
\usepackage{textcomp}%
\usepackage{manyfoot}%
\usepackage{booktabs}%
\usepackage{algorithm}%
\usepackage{algorithmicx}%
\usepackage{algpseudocode}%
\usepackage{listings}%
\usepackage{hyperref,bm}

\usepackage{subcaption}
\newdefinition{rmk}{Remark}

\begin{document}

\begin{frontmatter}



\title{Solving inverse problems in solid mechanics using isogeometric and immersed discretizations by optimizing a discrete loss}

 \author[label1]{M. Chasapi\corref{mycorrespondingauthor1}}
 \cortext[mycorrespondingauthor1]{Corresponding author}
\ead{margarita.chasapi@rwth-aachen.de}
%  \author[label1]{   }
\affiliation[label1]{organization={Institute of Structural Analysis and Dynamics, RWTH Aachen University, Mies-van-der-Rohe Str. 1, Aachen, Germany}}

\author[label2]{L. Amoudruz}
\author[label2]{P. Koumoutsakos}
 \affiliation[label2]{organization={Computational Science and Engineering Laboratory, Harvard University, 29 Oxford St, Cambridge, United States}}

%% Abstract
\begin{abstract}
We present a framework for the solution of inverse problems in mechanics with high-order isogeometric and finite element discretizations of the governing equations, using  the optimization of a discrete loss (ODIL). 
We study problems described by linear elliptic partial differential equations (PDEs) with unknown boundary conditions or material parameters, which are inferred together with the system state from sparse and noisy measurements. The PDE is first discretized and the inverse problem is then cast as the minimization of a loss comprising the residuals of the discrete system and the misfit between the discrete solution and the measurements, with gradients computed by automatic differentiation. The framework is flexible with respect to the underlying discretization: we employ B-spline discretizations on single- and multi-patch geometries, as well as immersed discretizations of level-set geometries on Cartesian background meshes with high-order quadrature on cut elements, thereby handling complex solids without body-fitted volumetric meshing. To accelerate the convergence of gradient-based optimizers, we deploy a hierarchy of nested spline spaces generated by knot refinement. This decomposition reduces the reconstruction error by an order of magnitude. We assess the framework on Poisson and linear elasticity problems in two and three dimensions, including the reconstruction of unknown Dirichlet data, the recovery of solution fields from sparse interior data at different noise levels, and the identification of the Young’s modulus of an elastic plate and of an immersed three-dimensional gyroid from noisy displacement measurements. We demonstrate that the method infers material properties with high accuracy while it is highly computationally efficient.

\end{abstract}



%% Keywords

\end{frontmatter}



\section{Introduction}
\label{sec1}
%% Labels are used to cross-reference an item using \ref command.

Inverse problems are ubiquitous in solid and structural mechanics~\cite{Bui1994,Mroz2005},
where quantities that cannot be measured directly, such as elastic moduli, constitutive
parameters, residual stresses~\cite{Schajer2006}, or applied loads and boundary
conditions~\cite{Andrieux2008}, must be inferred from indirect observations of the
deformation. Applications range from the identification of material properties from
full-field displacement measurements~\cite{Avril2008} and the detection of defects in
nondestructive evaluation and structural health monitoring~\cite{Chatzi2016}, to elastography in
biomechanics~\cite{Oberai2003} and the characterization of architected materials and
lattice structures produced by additive manufacturing. Such problems are typically
ill-posed~\cite{Bonnet2005,Ghattas2021}: the measurements are sparse and noisy so that the unknowns are not uniquely determined by the data and small
perturbations in the measurements can lead to large errors in the reconstruction. The classical  solution of inverse problems often requires a
large number of forward simulations and becomes computationally expensive when the forward problem
itself is costly to discretize and solve.

Classical  methods for the  solution of inverse problems in mechanics include  PDE-constrained optimization, data assimilation or system identification \cite{Alexanderian2026}. Beyond such methods, recent advances in the field of scientific machine learning and data-driven models offer new perspectives for differential problems and complex systems \cite{Quarteroni2025}.

Scientific machine learning has been widely adopted in computational mechanics in recent
years, from the discovery of neural constitutive laws from
measurements~\cite{Gavris2025,Gavris2026} to the automated identification of material
models from experimental data with frameworks such as
EUCLID~\cite{Flaschel2021,Flaschel2023,Abbasi2026} and the quantification of uncertainty in material parameters \cite{Gonzalez2026}. Physics-informed neural networks
(PINNs)~\cite{Lagaris1997,Raissi2019} have been applied to inverse problems in solid
mechanics~\cite{Haghighat2021}, including the estimation of spatially varying tissue
properties from force and displacement data~\cite{Kamali2023}, the identification of
inhomogeneous elastic moduli from full-field experiments~\cite{Bouclier2026} and material
characterization from partial-field response data~\cite{Motlagh2025}. PINNs are viewed as an alternative
to finite element model updating (FEMU)~\cite{Sauer2022,Sauer2026,Carforio2026}, whose
cost grows with the number of parameters and the expense of each forward solve. PINNs,
however, can be costly to train, converge slowly and rarely reach the accuracy of
established discretizations. The optimization of a discrete loss (ODIL)~\cite{Karnakov2024} retains the
discretization of classical numerical methods and incorporates it in the formulation of a loss function in the spirit of PINNs. In ODIL, the discrete form of the PDE is cast as a residual together with possible  data-misfit terms. In this context it is related to least-squares finite element methods and PDE-constrained optimization \cite{Bochev1998, Gunzburger2002}. In ODIL the loss is minimized by gradient-based optimization with automatic differentiation. ODIL thus inherits the
consistency, convergence and solver technology of the underlying discretizations while keeping the flexibility of machine learning tools. The optimization is performed in a gradient-based manner by exploiting automatic differentiation with widely available machine learning tools. ODIL has been shown to be orders of magnitude faster than PINNs while maintaining equal or higher
accuracy~\cite{Karnakov2024}. Moreover, ODIL has been applied to problems in fluid mechanics \cite{Buhendwa2025}, tumor growth \cite{Balcerak2024,Balcerak2025}, flow control \cite{Karnakov2026,Amoudruz2025} and it has been extended to quantify  uncertainty in the solution field and the model parameters  \cite{Amoudruz2026}.  A number of recent articles compare ODIL and PINNs highlighting relevant advantages and drawbacks \cite{Terrington2026,Carvalho2026,Luo2026}. 

Nevertheless, its applicability for problems relevant to solid mechanics and in particular with advanced discretization techniques has not been studied. 
 
 Beyond the Finite Element Method (FEM), isogeometric methods have attracted considerable interest as they unify geometric design and analysis: in Isogeometric Analysis (IGA), the spline representations used in Computer-Aided Design (CAD) also serve as the basis functions that approximate the solution \cite{Hughes2005}. A key challenge for the method is the boundary representation (B-rep) used in commercial CAD software, where 3D solids are defined only by their bounding surfaces and no volumetric description is available. Decomposition algorithms and multi-patch boundary representations for solid mechanics are discussed in \cite{Maquart2020,Chasapi2021}. A second challenge is that complex CAD geometries typically consist of multiple, non-conforming patches, so continuity at patch interfaces must be recovered by suitable coupling techniques. The continuity required depends on the problem at hand and can be enforced weakly through Nitsche’s method, penalty or mortar techniques; see \cite{Apostolatos2014} for an overview in the IGA setting.
Immersed methods have emerged as a promising alternative: by embedding the geometric representation into a background domain, they overcome the need for constructing a volumetric discretization. This family of methods has attracted considerable attention in the scientific computing community with related methods including the immersed boundary method \cite{Peskin2002}, the fictitious domain and finite cell method \cite{parvizian2007finite}, CutFEM \cite{burman2015cutfem} CutIGA \cite{Elfeverson2018}, high-order unfitted Galerkin discretization \cite{Lehrenfeld2018}, and the Shifted Boundary Method \cite{Main2018,Main2018b}. In these methods the geometric representation is decoupled from the discretization of the solution. In IGA Boolean operations and trimming are used  to represent complex shapes and geometries of practical relevance \cite{Rank2012,Elfeverson2018}. The meshes are unfitted with respect to the physical object of interest, as the background domain forms the basis for discretizing the particular problem. Among the challenges that arise with such methods in general and with respect to IGA in particular are, for instance, the numerical integration and stabilization for cut elements, conditioning, imposition of boundary conditions, and others \cite{Mittal2005, Marussig2018, Antolin2019,Marussig2018,Marussig2018b, Elfverson2019, Wunsch2025}. 

Recent research efforts focus on integrating scientific machine learning and spline-based methods. In \cite{Moller2026} a physics-informed framework is formulated in a collocation setting for linear problems in structural mechanics, where neural networks are trained to learn solution coefficients based on a spline basis that is determined a priori. A neural solver combining PINNs with multi-patch IGA is presented in \cite{Loukrezis2026}: formulated as an energy minimization, it uses local networks on the parametric space of each patch and interface networks trained to enforce continuity across patches. Spline-based physics-informed frameworks have also been proposed for flow reconstruction \cite{Jung2026} and forward solution approximation \cite{Rozza2026,Duvigneau}; they retain the compact representation, local support and analytical derivatives of splines, with fewer parameters and higher accuracy than classical PINNs. Recent works also explore ODIL for nonlinear problems and spline-based collocation in \cite{Paszynski2026, Yang2026}. Nevertheless, the majority of the above works focus so far on forward problems formulated on simple geometries while the treatment of inverse problems with more complex geometric representations that possibly result in multi-patch, trimmed or immersed discretizations is still an open issue.

In this work, we  propose a  framework for inverse problems in mechanics formulated on high-order discretizations in ODIL. The presented framework is flexible with respect to the underlying discretization and is applicable to finite element as well as isogeometric methods. Complex shapes are handled by exploiting the flexibility of splines, multi-patch representations and immersed domain methods. Our starting point is a variational setting and a residual-based formulation within the ODIL framework. Based on the discretization of the problem at hand, a loss function is formulated such that it integrates the residual of the PDE and an additional term for imposing measurements. In order to accelerate the convergence of gradient-based optimizers, we rely on multigrid decomposition and extend the idea in \cite{Karnakov2023} to a generalized algorithm tailored to high-order discretizations. We demonstrate the framework on linear elliptic PDEs from structural mechanics, using synthetic measurements on spline and finite element discretizations to infer: (i) displacement fields or boundary conditions from noisy  data, and (ii) elastic material properties of solids from noisy measurements. 

The manuscript is structured as follows: The methodology is presented in Section \ref{sec2}. 
In Section \ref{sec:examples} we provide several numerical examples to assess the framework for inverse problems. 
We summarize the main results and conclusions in Section \ref{sec4}.
                      
\section{Methodology}\label{sec2}

\subsection{Model problem}
\label{subsec1}
Throughout this work, we consider the setting of linear elliptic PDEs. We consider a domain $\Omega \subset \mathbb{R}^d$, and its boundary $\partial{\Omega}= {\Gamma}_D\cup{\Gamma}_N$ with $\Gamma_D \cap \Gamma_N = \varnothing$. Here $\Gamma_D$ and $\Gamma_N$ denote the part of the boundary equipped with Dirichlet and Neumann boundary conditions, respectively. We consider the elliptic PDE in the domain $\Omega$ equipped with boundary conditions on $\partial{\Omega}$ as:
\begin{equation}\label{eq1}
	%\begin{aligned}
\mathcal{L}u=\mathcal{F} \quad \text{in} \ \Omega,
\end{equation}
where $\mathcal{L}$ represents the differential operator, $u$ the unknown field, and $\mathcal{F}$ the right-hand side. 
We define the discrete weak formulation of the problem in Equation~\ref{eq1} as: find $u_h \in V_h$ such that 
\begin{equation}\label{eq2}
	a(u_h,v_h) = f(v_h), \qquad \forall v_h \in V_h.
\end{equation}
Here $V_h$ is a discrete subspace whose choice depends on the boundary conditions, $a(\cdot,\cdot)$ is a bilinear, continuous and coercive form and $f(\cdot)$ a linear, continuous functional. The discrete approximation yields a linear system 
\begin{equation}\label{eq3}
	{\bf{A}}_h{\bf{u}}_h= {\bf{f}}_h,
\end{equation}
where ${\bf{A}}_h$ $\in \mathbb{R}^{\mathcal{N}_h\times \mathcal{N}_h}$ is the stiffness matrix corresponding to the differential operator, ${\bf{f}}_h \in \mathbb{R}^{\mathcal{N}_h}$ is the vector representing the right-hand side in Equation~\eqref{eq1}, ${\bf{u}}_h \in \mathbb{R}^{\mathcal{N}_h}$ is the solution vector and $\mathcal{N}_h$ is the number of degrees of freedom.

\subsection{B-splines}
\label{subsec2}
\begin{figure}[!htb]
	\centering%
	\includegraphics[width=0.7\textwidth]{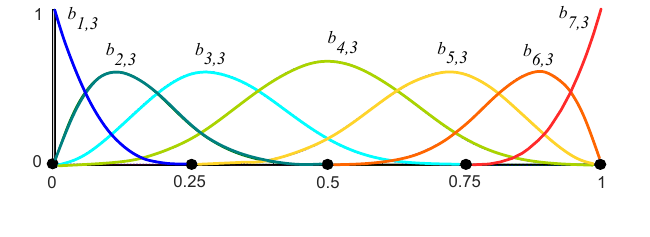} \\
	\caption{Univariate cubic B-spline basis.}\label{fig:spline}
\end{figure}

We briefly review the construction of B-spline functions used in the following for the geometry representation and solution discretization of the governing PDEs.  We introduce a knot vector $\Xi = \{\xi_1,\dots,\xi_{n+p+1}\}$ and the parametric space $
\hat{\Omega}=[0,1]^{{d}}$ such that $\xi_i \in [0,1]^{{d}}, i=1,\dots, n+p+1$. A univariate B-spline basis function is denoted as $b^j_{i_j,p}$, where $p$ is the degree and $i_j$ is the index of the basis function in the $j$-th parametric direction. The integers $p$ and $n$ represent the degree and number of basis functions, respectively, while the polynomial degree is assumed to be equal in all parametric directions. The B-spline basis is constructed employing the tensor product of univariate B-splines as:
\begin{equation}\label{spline}
	\mathcal{B}_{{\bf{i}},{p}}(\boldsymbol{\xi}) = \prod_{j=1}^{{{d}}} b_{i_j,p}^j(\xi^j),
\end{equation}
where the dimension ${d}$ of the parametric space coincides with the dimension of the physical space. Moreover, $\boldsymbol{\xi}=(\xi^1,\dots,\xi^{{d}})$ denotes the parametric coordinates, and ${\bf{i}}=(i_1,\dots,i_{{d}})$ is a vector representing a multi-index for the position in the tensor-product structure. In general, the B-spline basis is $C^{p-k}$-continuous at knots and $C^{\infty}$-continuous elsewhere, where $k$ denotes the multiplicity of the knot. The polynomial degree and number of basis functions can be increased while preserving the geometry by typical refinement strategies, such as $k$-refinement \cite{Cottrell2007}, employing degree elevation and knot insertion. This concept can be also extended to non-uniform rational B-splines (NURBS)\cite{Cottrell2009}. Figure~\ref{fig:spline} depicts an exemplary univariate B-spline basis for $p=3$. Splines are locally supported, resulting in compact representations with a sparse structure. We remark that high-order spline bases yield discrete operators (Equation~\eqref{eq3}) that are dense matrices with a higher number of non-zero entries compared to low-order basis functions. Based on the definition of B-splines in Equation~\eqref{spline}, the geometric map ${\bf{F}}$ representing the geometry of the domain $\Omega$ is given by:
\begin{equation}\label{splinemap}
	{\bf{F}}(\boldsymbol{\xi}) = \sum_{\bf{i}} \mathcal{B}_{{\bf{i}},p}(\boldsymbol{\xi})\bf{P_i},
\end{equation}
where the vector $\bf{P_i}$ contains the coordinates of the control points in physical space. The map ${\bf{F}}$ is assumed to be smooth and invertible with a piecewise smooth inverse. Based on these definitions, we can express the physical domain $\Omega$ as \begin{equation}\label{map_domain}
	\Omega = {\bf{F}}(\hat{\Omega}). 
\end{equation}
The B-spline space on the physical domain is defined as:
\begin{equation}\label{spline_space}
	S_h({\Omega}) = \text{span}\{\mathcal{B}_{{\bf{i}},p} \circ {\bf{F}}^{-1} \}. 
\end{equation}

\subsection{Multi-patch geometries}
\label{subsec3}
In this section we consider the case of complex geometries that are commonly adopted in practical applications. As already discussed in Section \ref{subsec2}, one can obtain simple domains with a single geometric map from the parametric to the physical space. More complex geometries can be represented with multiple subdomains, i.e. \emph{patches}. The latter can be understood as subdomains that may have different physical properties. In this work we assume $C^0$-continuity and conforming discretization at the interfaces between adjacent patches without loss of generality. The interested reader is further referred to \cite{Cottrell2007,Kapl2017,Kapl2017b} for more details on preserving higher-order continuity in spline discretizations and also to \cite{Dittmann2019,Chasapi2020,Chasapi2024} for coupling techniques in solid mechanics. 

\begin{figure}[!htb]
	\centering%
	\includegraphics[width=0.7\textwidth]{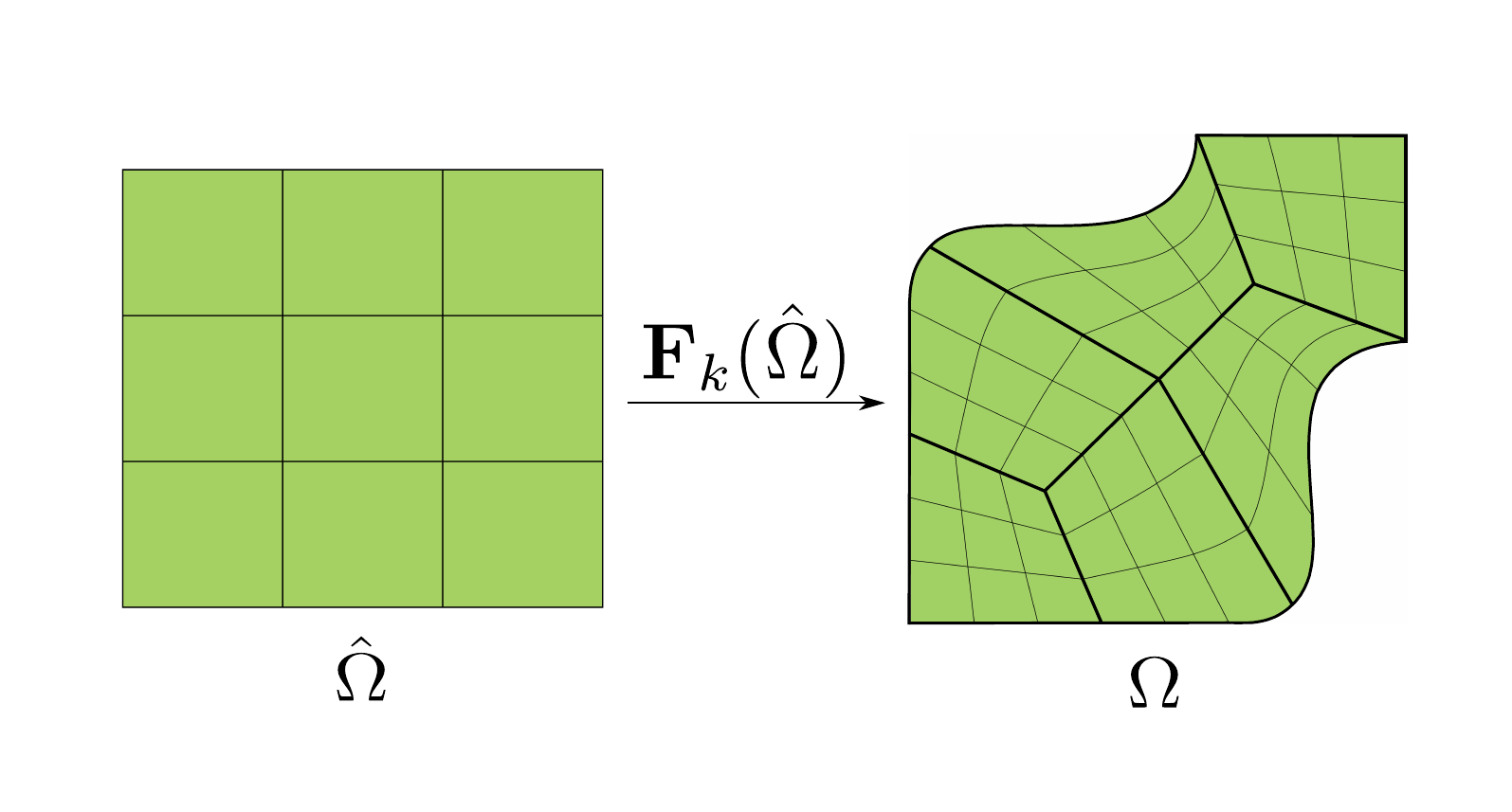} \\
	\caption{Multi-patch geometry obtained by B-spline mappings. The patch interfaces are denoted in bold for the domain $\Omega$.}\label{fig:mapping}
\end{figure}

We express the domain $\Omega$ as a union of $n_p$ patches such that
\begin{equation}\label{multi_patch}
\overline{\Omega} = \bigcup_{k=1}^{n_p} {\overline{\Omega}}_k,
\end{equation}
where $\Omega_k \cap \Omega_m = \varnothing$ for $m \ne k$ with the same  parametric space $\hat{\Omega} = [0,1]^{{d}}$ for each patch. Following Equation~\eqref{map_domain}, we can express the physical domain as
\begin{equation}\label{multi_domain}
\Omega_k = {\bf{F}}_k(\hat{\Omega}),
\end{equation}
where ${\bf{F}}_k$ represents the geometric map that corresponds to the $k$-th patch. The approximation space $S_h^{(k)}$ in the patch $\Omega_k$ reads 
\begin{equation}\label{multi_space}
S_h^{(k)}({{{{\Omega}}_k}}) = \text{span}\{\mathcal{B}_{{\bf{i}},p}^{(k)} \circ {\bf{F}}_k^{-1} \},
\end{equation}
where $\mathcal{B}_{{\bf{i}},p}^{(k)}$ are the B-splines associated to the $k$-th patch. Figure~\ref{fig:mapping} illustrates the spline mapping for an exemplary domain $\Omega$ with $k=1,\dots,6$. We  assume conforming patches with matching discretization at adjacent interfaces without loss of generality, so that for each interface $\Gamma_{k,m}=\partial{\Omega_k}\cap\partial{\Omega_m} \ne \varnothing$ there exists a $\beta^{(m)} \in {\mathcal{B}_{{\bf{i}},p}^{(m)}}$ for all $\beta^{(k)} \in {\mathcal{B}_{{\bf{i}},p}^{(k)}}$, such that ${\beta^{(k)}}{\vert{_{\Gamma_{k,m}}}} = {\beta^{(l)}}{\vert_{\Gamma_{k,m}}}$, and vice versa. The interested reader is further referred to \cite{Apostolatos2014} for a general discussion on non-conforming spline discretizations and coupling techniques.

\subsection{Immersed domains}
\label{subsec4}
\begin{figure}[!htb]
	\centering%
	\includegraphics[width=0.7\textwidth]{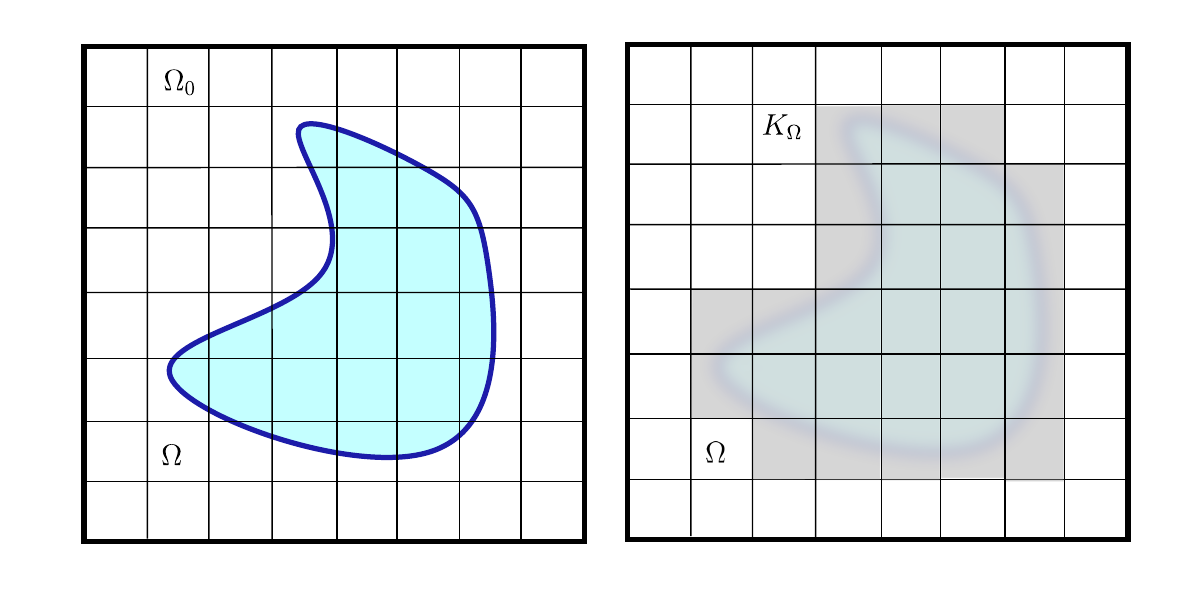} \\
	\caption{The domain $\Omega$ is embedded in a background mesh. The subset of background elements $K_{\Omega}$ that have a non-empty intersection with $\Omega$ is denoted in grey.}\label{fig:immersed}
\end{figure}

In immersed methods the computational domain is embedded in a background grid, which forms the basis for discretizing the underlying PDE. We assume that $\Omega$ is immersed in a larger background domain $\Omega_0$ where
\begin{align}\label{eq:boundingbox}
\Omega\subset\Omega_0\subset\mathbb{R}^d\,.
\end{align}
Here, the domain $\Omega$ is built implicitly, given a level-set function $\phi:\mathbb{R}^3\to\mathbb{R}$. The implicit domain $\Omega$ can then be described as
\begin{equation}\label{eq:implicit}
\Omega = \{\mathbf{x}\in\mathbb{R}^3\,|\,\phi(\mathbf{x})\leq 0\},
\end{equation}
where the position vector $\mathbf{x}$ contains the spatial coordinates. We note that the geometry
$\Omega$ can be further transformed using a mapping
$\tilde{\bm{F}}:\Omega_0\to\mathbb{R}^d$ \cite{Antolin2019, Chasapi2023}. In the following, we assume $\Omega_0$ to be a Cartesian grid with a  mesh  as shown in Figure \ref{fig:immersed}. Thus, the set of background elements $K_{\Omega}$ that have a non-empty intersection with $\Omega$ can be defined
\begin{equation}\label{mesh_subset}
K_{\Omega} := \left\lbrace \kappa \in \mathcal{K} : \kappa \cap \Omega \neq\emptyset
 \right\rbrace,
\end{equation}
where the background mesh corresponding to the background domain $\Omega_0$ is denoted as $\mathcal{K}$. For simplicity, we consider that the latter coincides exactly with $\Omega_0$. Thereafter, the background mesh forms the basis for constructing a discrete functional space. We introduce a discrete space $V_{h,0}$ defined on the background domain $\Omega_0$ and spanned by a basis as 
\begin{align}
V_{h,0} = \text{span}\left\lbrace \mathcal{B}_{i,p},\
i=1,\dots,\mathcal{N}_{h,0} \right\rbrace.
\end{align}
Here $\left\lbrace\mathcal{B}_{i,p}\right\rbrace_{i=1}^{\mathcal{N}_{h,0}}$ is a generic basis, while $\mathcal{N}_{h,0}=\text{dim}\left(V_{h,0}\right)$. The goal is to solve the problem at hand on the domain $\Omega$. For this purpose, the discrete subspace $V_h$ is a smaller space defined as
\begin{align}\label{eq:space}
V_h = \text{span}\left\lbrace \mathcal{B}_{i,p} \in V_{h,0}
\ \vert\ \text{supp}(\mathcal{B}_{i,p}) \cap \Omega\neq\emptyset \right\rbrace,
\end{align}
and $\mathcal{N}_h$ is defined as in Equation~\ref{eq3}, while it holds that $\mathcal{N}_h\leq\mathcal{N}_{h,0}$. In this way the basis functions are defined on
$\Omega_0$. Given Equation~\eqref{eq:space} a set of basis functions becomes active, i.e.~the basis functions whose support intersects $\Omega$. The remaining basis functions are inactive and are not considered since they do not contribute to the solution discretization.
In addition, from Figure \ref{fig:immersed} it becomes clear that $K_{\Omega}$ contains both full and partially cut elements, while the rest of the elements become empty. Cut elements may result in ghost degrees of freedom that are outside the physical domain. We remark that the integrals over full elements can be computed with standard  numerical integration techniques, while integrals over the active part of cut elements require tailored quadrature as it will be discussed later on.
Based on the above definitions of our problem on $\Omega$, the mesh is decoupled from the solution discretization. Immersed methods are therefore flexible alternatives to traditional boundary fitted discretizations such as, for example, spline multi-patches that are described in the previous sections.
We remark that the numerical example discussed in Section \ref{sec3.2.2} is based on the use of high-order finite element discretizations (i.e., CutFEM~\cite{burman2015cutfem,Burman2025}). We assume minimum $C^0$-continuity instead of maximum $C^{p-k}$-continuity for a polynomial degree $p$ and multiplicity of the knot $k$ as discussed in Section~\ref{subsec2}.
The present framework is flexible with respect
to the chosen discretization space for $V_{h,0}$, and  can be applied in
combination with other immersed domain techniques, such as Isogeometric Analysis~\cite{Hughes2005} or Finite Cell Method~\cite{parvizian2007finite} and high-order unfitted FEM~\cite{Lehrenfeld2018,Martorell2024}.

We rely upon existing high-order quadrature algorithms for the computation of integrals over such immersed discretizations \cite{Antolin2026}. Besides quadrature, further challenges are the application of Dirichlet boundary conditions and the conditioning of stiffness matrices arising from such discretizations. The first aspect is not considered in this work, that is Dirichlet boundary conditions are only applied on boundaries of the computational domain that are not affected by cut operations. To address the second issue of poorly conditioned stiffness matrices arising from reducing the active support of some basis functions, we adopt a simple diagonal scaling preconditioner \cite{Antolin2019}. Based on the discrete system in Equation~\ref{eq3}, we apply the preconditioning in a symmetric manner as
\begin{align}\label{eq:precond_system}
	{\bf{D}}{\bf{A}}_h{\bf{D}}\tilde{\bf{u}}_h= {\bf{D}}{\bf{f}}_h, \\
    {\bf{u}}_h = {\bf{D}}\tilde{\bf{u}}_h, \nonumber
\end{align}
where ${\bf{D}}$ is an algebraic preconditioner defined as 
\begin{equation}\label{eq:precond_matrix}
	{\bf{D}} = \text{diag}\left(\frac{1}{\sqrt{A_h^{(1,1)}}}, \frac{1}{\sqrt{A_h^{(2,2)}}}, \dots, \frac{1}{\sqrt{A_h^{(\mathcal{N}_h,\mathcal{N}_h)}}}\right).
\end{equation}
Here, the diagonal entries of the stiffness matrix are denoted as $A_h^{(i,i)}$ for $i=1,\dots,\mathcal{N}_h$. We remark that although numerical investigations have shown that the preconditioned system exhibits good behavior for high-order spline discretizations, this may not be the case for high-order discretizations in general (e.g. Finite Cell Methods \cite{Deprenter2017}). The present numerical investigations exhibit stable behavior with moderate condition numbers using the above preconditioning. A thorough investigation of conditioning is beyond the scope of this work; the interested reader is further referred to \cite{Deprenter2017} for a detailed discussion and \cite{Dauge2015} for tailored stabilization techniques.

\subsection{ODIL framework}
\label{subsec5}
We formulate the ODIL methodology using the discretizations presented in the previous sections. We consider the residual of the discrete problems in Equations~\ref{eq3} and \ref{eq:precond_system} $F_i({{\mathbf{u}_h}; \boldsymbol{\theta}})$ for $i=1,\dots,N_F$. This refers to the discretized problem and its boundary conditions evaluated at the degrees of freedom. We define the ODIL loss function as:
\begin{equation}\label{loss_pde}
\mathcal{L}_h^{PDE}(\mathbf{u}_h ; \boldsymbol{\theta}) = \frac{1}{N_F} \sum_{i=1}^{N_F} [F_i(\mathbf{u}_h ; \boldsymbol{\theta})]^2,
\end{equation}
where ${\mathbf{u}}_h \in \mathbb{R}^{\mathcal{N}_h}$ is the vector of unknown degrees of freedom as defined in Equation~\ref{eq3} and \ref{eq:precond_system} and $\boldsymbol{\theta} \in \mathbb{R}^{\mathcal{N}_{\theta}}$ represents the unknown parameters of the model. Next, we aim to find unknown fields and parameters by minimizing the loss as 
\begin{equation}\label{argmin}
\mathbf{u}_h^* ; \boldsymbol{\theta}^* = \underset{\mathbf{u}_h \in \mathbb{R}^{\mathcal{N}_h}, \ \boldsymbol{\theta} \in \mathbb{R}^{\mathcal{N}_{\theta}},}{\operatorname{arg min}} 
\mathcal{L}_h^{PDE}(\mathbf{u}_h ; \boldsymbol{\theta}).
\end{equation}
Thus, the solution of the PDE can be computed by minimizing the sum of the discrete residuals at the discretization points.  Throughout this work we are interested in inverse problems, where the problem description such as its parameters or boundary conditions is partially unknown and needs to be inferred from measurements. We assume a set of measurements $\{y_j\}_{j=1}^{N_{data}}$ and the operator $T_j({\mathbf{u}_h; \boldsymbol{\theta}})$ corresponding to the measurements for $j=1,\dots,N_{data}$. Then, we can solve the inverse problem by minimizing the loss function as
\begin{equation}\label{loss}
\mathcal{L}_h(\mathbf{u}_h ; \boldsymbol{\theta}) =  \mathcal{L}_h^{PDE} + \frac{\lambda_{data}}{N_{data}}\sum_{j=1}^{N_{data}} (y_j - T_j({\mathbf{u}_h; \boldsymbol{\theta}}))^2.
\end{equation}
Here, $\lambda$ is a positive constant that describes the importance of fitting the data with respect to satisfying the PDE. In the numerical experiments of this work, we minimize the loss function of Equation~\ref{loss} by computing gradients with automatic differentiation and exploiting gradient-based tools that are available in Pytorch \cite{Paszke2019}.

\subsection{Spline-based multigrid decomposition}
\label{subsec6}
In this section we present an algorithm for multigrid decomposition tailored to spline discretizations.
Gradient-based methods operate locally, which may lead to slow convergence. In order to accelerate the convergence of gradient-based optimization, we propose a multigrid technique that is suitable for problems formulated on high-order discretizations and involve discrete spline fields. Multigrid techniques based on linear interpolation have been successfully adopted within ODIL in \cite{Karnakov2023} to accelerate the convergence of optimization. Here, we extend this concept to high-order discretizations. In the following we restrict ourselves to the single-patch case, although the extension to multiple patches is in principle also possible.

Let us consider the discrete grid for the problem in Equation~\ref{eq3} with $\mathcal{N}_h$ degrees of freedom. Next, we introduce a hierarchy of coarser grids with $\mathcal{N}_{h,\ell}$ degrees of freedom for $\ell=1,\dots,L$ with $L$ being the number of levels and $\mathcal{N}_{h,1}=\mathcal{N}_h$. Here we assume that the knot vector $\Xi_{\ell+1}$ at each coarse level is a subset of the knot vector at the finer level $\Xi_\ell$ for $\ell=1,\dots,L-1$. Based on Equation~\ref{spline_space}, the B-spline space at each coarse level is $S_{h,\ell}({\Omega}) \subset S_h({\Omega})$, for $\ell=2,\dots,L$. With this at hand, we construct grid-transfer operators. Given that the approximation spaces are nested, we construct prolongation operators $P_{\ell}$ for $\ell=1,\dots L-1$ from coarse to finer levels based on the \emph{k}-refinement strategy \cite{Cottrell2007}. We remark that restriction operators from fine to coarse grids are obtained by transposing the prolongation operator at the respective level. Based on the unknown field $u_h \in V_h$ in Equation~\ref{eq2}, we can now define the multigrid decomposition as:
\begin{equation} 
u_h=M_L(u_1,\dots,u_L), 
\end{equation} 
where $M_L$ is the multigrid decomposition operator defined as:
\begin{equation} 
\ M_L(u_1,\dots,u_L)=u_1+P_1u_2+\dots+P_1P_2\cdots P_{L-1}u_L.
\end{equation} 
Here $u_\ell$ is the unknown field on the respective grid with $N_{h,\ell}$ degrees of freedom for $\ell=1,\dots,L$, and $P_{\ell}$ is the prolongation operator from a coarse grid to a finer grid for $\ell=1,\dots,L-1$.  

From a computational viewpoint, we iteratively update the solution at each level and project it from fine to coarser levels in order to construct the multigrid decomposition. Considering a fine grid solution $u_\ell \in V_{h,\ell}$ of the problem at hand at the $\ell$-th level, we can define it as a linear combination of basis functions and the unknown solution coefficients ${\bf{u}}_\ell$ of Equation~\ref{eq3} as  
\begin{equation}\label{fine_solution}
	u_\ell = \sum_{{i}} \mathcal{B}^{\ell}_{{{i}},p}(\boldsymbol{\xi})\text{u}_{\ell,i}, \quad i=1,\dots,\mathcal{N}_{h,\ell}.
\end{equation}
In analogy, the coarse grid solution at the $(\ell+1)$-th level can also be defined as a linear combination of spline functions and unknown solution coefficients ${\bf{u}}_{\ell+1}$ as  
\begin{equation}\label{coarse_solution}
	u_{\ell+1} = \sum_{{j}} \mathcal{B}^{\ell+1}_{{{j}},p}(\boldsymbol{\xi}){\text{u}}_{\ell+1,j}, \quad j=1,\dots,\mathcal{N}_{h,\ell+1}.
\end{equation}
Here, the polynomial degree in Equations~\ref{fine_solution}-\ref{coarse_solution} is assumed to be equal at all levels. We remark that in the numerical experiments of this work we fix the polynomial degree of splines for all levels and perform knot refinement algorithms to obtain coarse grids, although reducing the polynomial degree of functions at the coarse level is in general also possible. This bears connections to \textit{h}-multigrid methods that have been introduced as efficient solvers for IGA in the past \cite{Donatelli2015,Hofreither2017}. The relation between the spline basis at the fine level and the spline basis at the coarse level can be expressed in matrix notation as:
\begin{equation}\label{coarse_fine}
	\mathbf{B}_p^{\ell+1} = \mathbf{P}_{\ell}^T\mathbf{B}_p^{\ell},
\end{equation}
where $\mathbf{P}_{\ell}$ is the prolongation operator in matrix notation, and $\mathbf{B}_p^{\ell}$,  $\mathbf{B}_p^{\ell+1}$ are matrices collecting the fine and coarse level spline functions, respectively. We remark that the prolongation operator is constructed by employing the Kronecker product of univariate prolongations. With this at hand we perform an $L^2$-projection such that the coarse grid solution $u_{\ell+1} \in V_{h,\ell+1}$ satisfies 
\begin{equation}\label{projection}
(u_{\ell+1},c)=(u_\ell,c), \quad \forall c \in V_{h,\ell+1},
\end{equation} 
where $\mathcal{N}_{h,\ell+1}=\text{dim}(V_{h,\ell+1})$.
After substituting Equations~\ref{fine_solution}-\ref{coarse_solution} and considering Equation~\ref{coarse_fine} we obtain 
\begin{align}\label{projection_system_integral}
\int_{\Omega} u_{\ell+1}c \ \textrm{d}\Omega &= \int_{\Omega}  \mathcal{B}^{\ell+1}_{{{i}},p}  \mathcal{B}^{\ell+1}_{{{j}},p} \textrm{d}\Omega \ \text{u}_{\ell+1,i}, \qquad \quad \ i,j=1,\dots,\mathcal{N}_{h,\ell+1} \\
\int_{\Omega} u_{\ell}c \  \textrm{d}\Omega &= \int_{\Omega}  \mathcal{B}^\ell_{{{i}},p} \cdot  (  P_{\ell}^{i,j}\mathcal{B}^\ell_{{{j}},p}  ) \textrm{d}\Omega  \ \text{u}_{\ell,i} , \qquad i,j=1,\dots, \mathcal{N}_{h,\ell}
\end{align} 
where $P_{\ell}$ represents the prolongation from the coarse grid at the $(\ell+1)$-th level to the finer grid at the $\ell$-th level. The expression can be rewritten in matrix form as:
\begin{equation}\label{projection_system}
\mathbf{M}_{\ell+1} \mathbf{u}_{\ell+1}= \mathbf{P}_{\ell}^T\mathbf{M}_\ell\mathbf{u}_\ell,
\end{equation} 
where $\mathbf{M}_\ell$ and $\mathbf{M}_{\ell+1}$ denote the mass matrices associated to the fine and coarse level, accordingly. After solving Equation~\ref{projection_system}, we obtain the solution coefficients $\mathbf{u}_{\ell+1}$ at the coarse level that is used as a fine grid solution for the next iteration. We remark that throughout this work we assemble the mass matrix at the fine level explicitly. Alternatively, fast assembly techniques based on matrix-free operations and sum-factorization can be applied. The solution of Equation~\eqref{projection_system} is inexpensive for moderate size grids, while approximating the inverse of the mass matrix $\mathbf{M}_{\ell+1}$ can further eliminate the computational bottleneck for large-scale problems. Although beyond the scope of the present work, the interested reader is also referred to previous works on multigrid methods as efficient solvers for multi-patch spline discretizations \cite{Takacs2020} and immersed methods \cite{Deprenter2020}.

The decomposition procedure is outlined in Algorithm~\ref{algo1} in two dimensions. It builds a hierarchy of nested spline spaces and decomposes a given field into multilevel components. At each level, the current solution $\mathbf{u}_\ell$ is restricted to the next coarser level via an $L^2$-projection, by solving the system in Equation~\eqref{projection_system}. The component $\mathbf{d}_\ell$ not captured by this coarser representation is obtained as the difference between $\mathbf{u}_\ell$ and the prolongated coarse approximation $\mathbf{P}_\ell \mathbf{u}_{\ell+1}$. This process is repeated recursively until the coarsest level is reached. Algorithm~\ref{algo2} outlines the reconstruction of the solution $\mathbf{u}_h$ from the multilevel components and prolongation operators computed in Algorithm~\ref{algo1}. This procedure is the adjoint of the decomposition in Algorithm~\ref{algo1} and allows the multilevel representation to be used directly within the optimization.

\makeatletter
% Reinsert missing \algbackskip
\def\algbackskip{\hskip-\ALG@thistlm}
\makeatother
\begin{algorithm}
\caption{Spline hierarchy construction and multigrid decomposition}\label{algo1}
%\hspace*{\algorithmicindent} \textbf{Input} \\
%\hspace*{\algorithmicindent} \textbf{Output}
\begin{algorithmic}[1]
\Procedure{[$\{\Xi_\ell\}_{\ell=1}^{L},\{\mathbf{P}_\ell\}_{\ell=1}^{L-1},\{\mathbf{M}_\ell\}_{\ell=1}^{L},\{\mathbf{d}_\ell\}_{\ell=1}^{L}$] = SPLINE-MULTIGRID}{$\mathbf{u}_h,\Xi,p,L$}
\State \emph{Build knot-vector hierarchy (finest $\to$ coarsest)}:
\State $\Xi_1 \gets \Xi$
\For{$\ell = 1,\dots,L-1$}
    \State $\Xi_{\ell+1} \gets \textsc{Coarsen}(\Xi_\ell,p)$
\EndFor
\State \emph{Assemble prolongation operators (level $\ell+1\to\ell$)}:
\For{$\ell = 1,\dots,L-1$}
    \State $\mathbf{P}_\ell \gets \mathbf{P}_1(\Xi_{\ell+1},\Xi_\ell)\otimes \mathbf{P}_2(\Xi_{\ell+1},\Xi_\ell)$
\EndFor
\State \emph{Assemble mass matrices on every level}:
\For{$\ell = 1,\dots,L$}
    \State $\mathbf{M}_\ell \gets \textsc{AssembleMass}(\Xi_\ell \otimes \Xi_\ell)$
\EndFor
\State \emph{Decompose the finest-level field into multilevel components}:
\State $\mathbf{u}_1 \gets \mathbf{u}_h$ \Comment{full-field at the finest level}
\For{$\ell = 1,\dots,L-1$}
    \State $\mathbf{r}_{\ell+1} \gets \mathbf{P}_\ell^{\mathsf T} \mathbf{M}_\ell \mathbf{u}_\ell$ \Comment{restrict field to next coarser level}
    \State $\mathbf{u}_{\ell+1} \gets \mathbf{M}_{\ell+1}^{-1} \mathbf{r}_{\ell+1}$ \Comment{sparse solve}
    \State $\mathbf{d}_\ell \gets \mathbf{u}_\ell - \mathbf{P}_\ell \mathbf{u}_{\ell+1}$ \Comment{detail missing from the coarse representation}
\EndFor
\State $\mathbf{d}_L \gets \mathbf{u}_L$ \Comment{remaining coarsest-level component}
\EndProcedure
\end{algorithmic}
\end{algorithm}

\makeatletter
% Reinsert missing \algbackskip
\def\algbackskip{\hskip-\ALG@thistlm}
\makeatother
\begin{algorithm}
\caption{Multigrid reconstruction of solution field}\label{algo2}
%\hspace*{\algorithmicindent} \textbf{Input} \\
%\hspace*{\algorithmicindent} \textbf{Output}
\begin{algorithmic}[1]
\Procedure{[$\mathbf{u}_h$] = RECONSTRUCT}{$\{\mathbf{d}_\ell\}_{\ell=1}^{L},\{\mathbf{P}_\ell\}_{\ell=1}^{L-1}$}
\State \emph{Start from the coarsest-level component}:
\State $\mathbf{u}_L \gets \mathbf{d}_L$
\For{$\ell = L-1,\dots,1$}
    \State $\mathbf{u}_\ell \gets \mathbf{P}_\ell \mathbf{u}_{\ell+1}$ \Comment{prolongate current coarse solution}
    \State $\mathbf{u}_\ell \gets \mathbf{u}_\ell + \mathbf{d}_\ell$ \Comment{add in next level's detail}
\EndFor
\State $\mathbf{u}_h \gets \mathbf{u}_1$
\EndProcedure
\end{algorithmic}
\end{algorithm}

\section{Results}\label{sec:examples}
We demonstrate the capabilities of the framework using numerical examples for the Poisson and linear elasticity problems formulated on high-order discretizations. First, we illustrate its performance through inverse problems on single-patch spline geometries. Thereafter, we investigate its capabilities to handle more complex geometric representations including multi-patch discretizations and immersed domains. The results obtained in the numerical examples of this section are based on the open-source Python isogeometric toolbox \textit{pyiga} \cite{pyiga} for spline discretizations and the newly released QUGaR libray \cite{QUGaR} for complex immersed domains. The latter handles the high-order quadrature and geometric representation through level-set functions within FEniCS \cite{FEniCS}. The optimization is performed with the Adam \cite{Kingma2014} or LBFGS \cite{Liu1989} optimizer. The numerical tests were carried out on MacBook Pro Intel Core i7 with 32 GB of RAM.

\subsection{Poisson equation}\label{sec3.1}
For the Poisson equation the  formulation reads in strong form:  find $u \in H_{0,{\Gamma_D}}^1(\Omega)$ such that
\begin{equation}\label{eq1a}
	\begin{cases}
		- \Delta u &= {f} \ \quad \text{in} \ \Omega \\
		\quad \ \ u &= g \ \quad \text{on} \ \Gamma_D \\
		\quad \ \displaystyle \frac{\partial{u}}{\partial{\boldsymbol{n}}} &= 0 \ \quad \text{on} \ \Gamma_{N}, 
	\end{cases}
\end{equation}
where $\Gamma_D$ denotes the Dirichlet part of the boundary. We define $H_{0,{\Gamma_D}}^1(\Omega) \subset H^1(\Omega)$ as the subspace of functions in $H^1(\Omega)$ such that functions vanish on the Dirichlet boundary. The Neumann part of the boundary is denoted as $\Gamma_N$. Furthermore, ${f} \in L^2(\Omega)$ is the source term, $g$ denotes the Dirichlet boundary condition and  $\boldsymbol{n}$ the outward unit normal to the boundary $\partial{\Omega}$. We assume homogeneous Neumann boundary conditions without loss of generality. We can now write the discrete weak formulation of the problem in a similar manner as Equation~\eqref{eq2}: find $u_h \in V_h \subset H_{0,\Gamma_D}^1(\Omega)$ such that 
\begin{equation}\label{eq2a}
	a(u_h,v_h) = f(v_h), \qquad \forall v_h \in V_h,
\end{equation}
where $V_h \subset H_{0,\Gamma_D}^1(\Omega)$ is the finite-dimensional subspace spanned by a B-spline basis. The approximation of the space $H_{0,\Gamma_D}^1(\Omega)$ can then be expressed as
\begin{equation}\label{eq3a}
V_h = \{ u  \in H_{0,{\Gamma_D}}^1 : u \vert_{\Omega_k} \in S_h^{(k)}({{{{\Omega}}_k}}) \},
\end{equation}
where $S_h^{(k)}({{{{\Omega}}_k}})$ is the spline space of the $k$-the patch as defined in Equation~\eqref{multi_space} for $k=1,\dots,n_p$.
The bilinear form $a(\cdot,\cdot)$ and the linear functional $f(\cdot)$ read:
\begin{equation}\label{eq3b}
	\begin{aligned}
		a(u_h,v_h) &= \int_{{\Omega}} \nabla{u}_h \cdot \nabla{v}_h \, \textrm{d}\Omega, \\
		f(v_h) &= \int_{{\Omega}} {f} v_h \, \textrm{d}\Omega.
	\end{aligned}
\end{equation}

\subsubsection{Quarter cylinder}\label{sec3.1.1}
\begin{figure}[!h]
	\centering
	\includegraphics[width=0.8\textwidth]{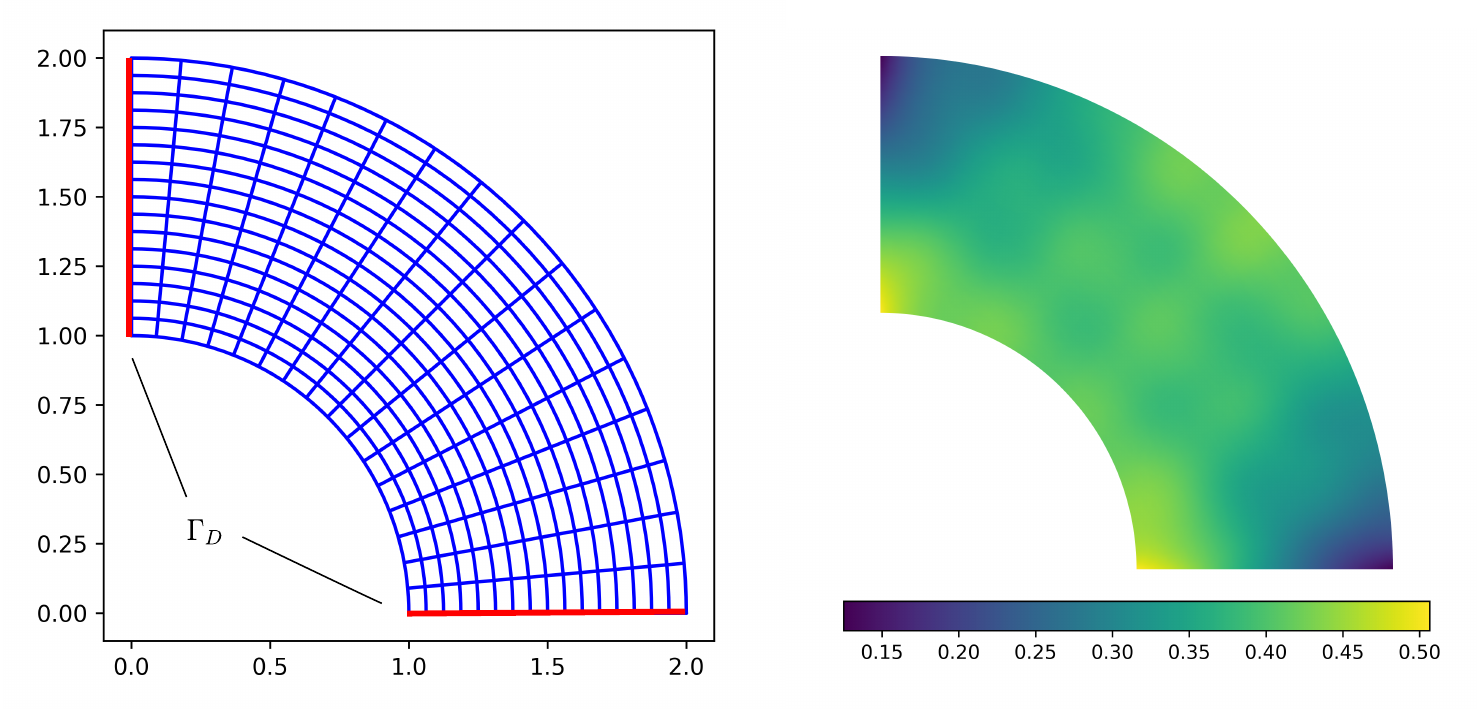} \\
	\caption{Example 3.1.1: Geometry and reference solution of the quarter cylinder.}\label{fig:cylinder}
\end{figure}

In the first example, we consider a two-dimensional geometry of a one-quarter cylindrical ring. 
Non-homogeneous Dirichlet boundary conditions are imposed on the straight boundaries of the domain, where $g=e^{-(x-0.8)^2-(y-0.8)^2}$. Moreover, the source term is set as $f = 3 \sin(10x)\cos(10y)$. The geometry is discretized with cubic $C^2$-continuous B-splines and a mesh with 50 elements per direction, which results in $\mathcal{N}_h=2809$ degrees of freedom. The geometry and reference solution for the above setup are illustrated in Figure~\ref{fig:cylinder}.  

We first consider an inverse problem, where the Dirichlet boundary condition is unknown. The problem is ill-posed, and the goal is to reconstruct the solution of the Poisson equation from sparse, noisy measurements on the boundary $\Gamma_D$. For this purpose, we construct synthetic data for the boundary condition $\{g_j\}_{j=1}^{N_{data}}$ such that the solution takes known values $U_j$ in a finite set of measurement points for $j=1,\dots, N_{data}$. In this example, we impose the boundary condition on $N_{data}=50$ randomly selected points that are placed on the Dirichlet boundary $\Gamma_D$. The loss function includes terms for the discretization of the squared residual and the imposition of known values as:
\begin{equation}
\mathcal{L}_h(\mathbf{u}_h) =  \sum_{\overline{\Omega}}({\bf{A}}_h{\bf{u}}_h - {\bf{f}}_h)^2 + \frac{\lambda_{data}}{N_{data}} \sum_{i=1}^{\mathcal{N}_h} (\chi_i({\bf{u}}_{h,i} - U_i))^2.
\end{equation}  
Here, we assume that the set of measurement points $\{x_j\}_{j=1}^{N_{data}}$ is a subset of the control points. In case a control point $i$ contains a measurement $j$, we set $U_i={U}_j$ and introduce a mask field $\chi_i=1$, otherwise $\chi_i=0$. Note that interpolation to a grid different from the control points is, in principle, possible in order to integrate the measurements. To generate the reference solution, we solve the discrete problem with the Dirichlet boundary condition $u=g$ on $\Gamma_D$.

\begin{figure}[!h]
	%     \centering
	\begin{subfigure}[b]{0.49\textwidth}
		\centering
		\includegraphics[width=\textwidth]{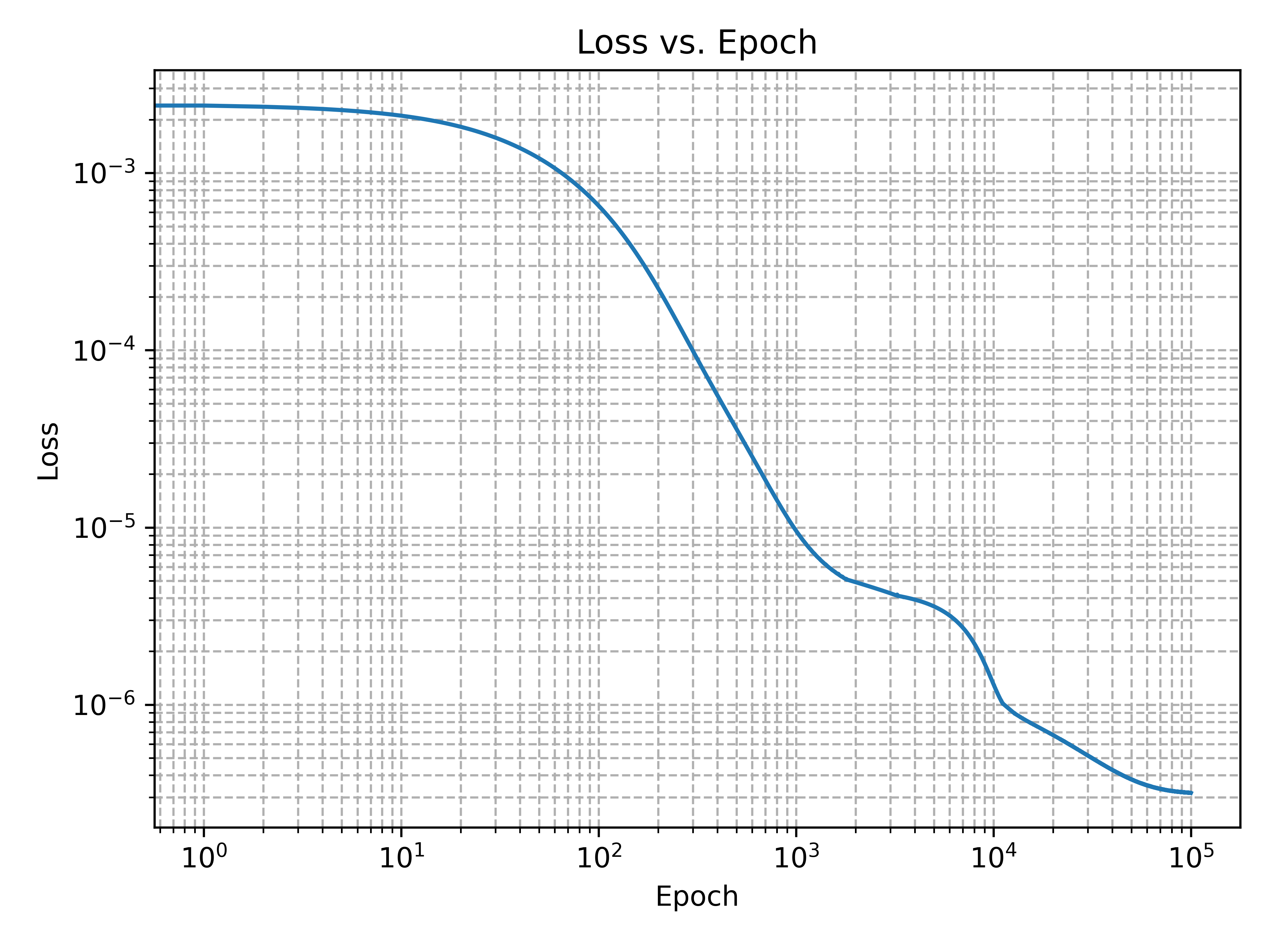}
		\caption{Loss decay}
		\label{fig:loss_cylinder}
	\end{subfigure}
	%     \hfill
	\begin{subfigure}[b]{0.49\textwidth}
		\centering
		\includegraphics[width=\textwidth]{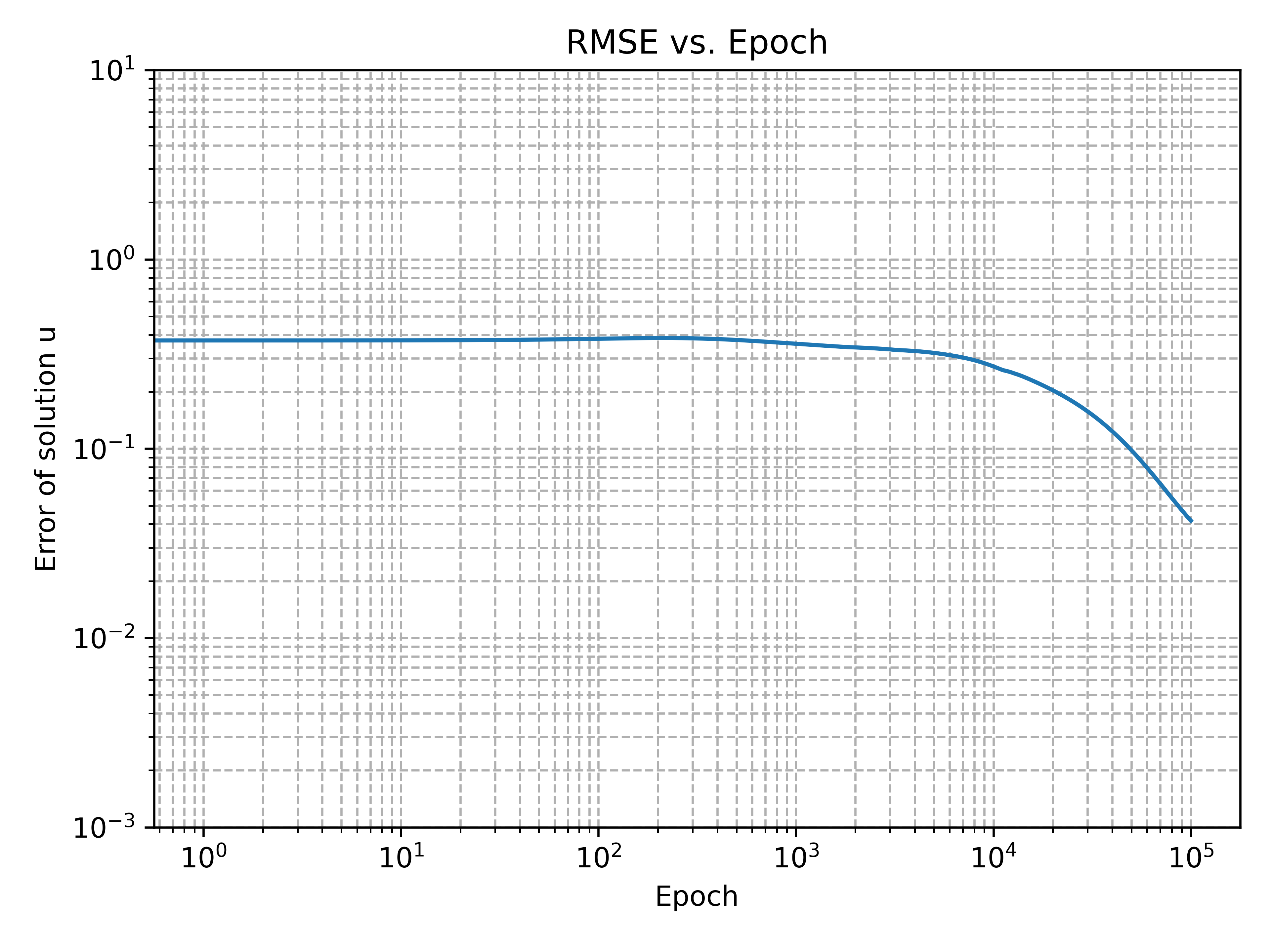}
		\caption{Error analysis}
		\label{fig:error_cylinder}
	\end{subfigure}
	\caption{Example 3.1.1: Loss decay and RMSE vs.\ number of epochs for the solution of the inverse problem using spline-based ODIL with Adam.}
	\label{fig:results_cylinder}
\end{figure}

\begin{figure}[!h]
	\centering
	\includegraphics[width=1.0\textwidth]{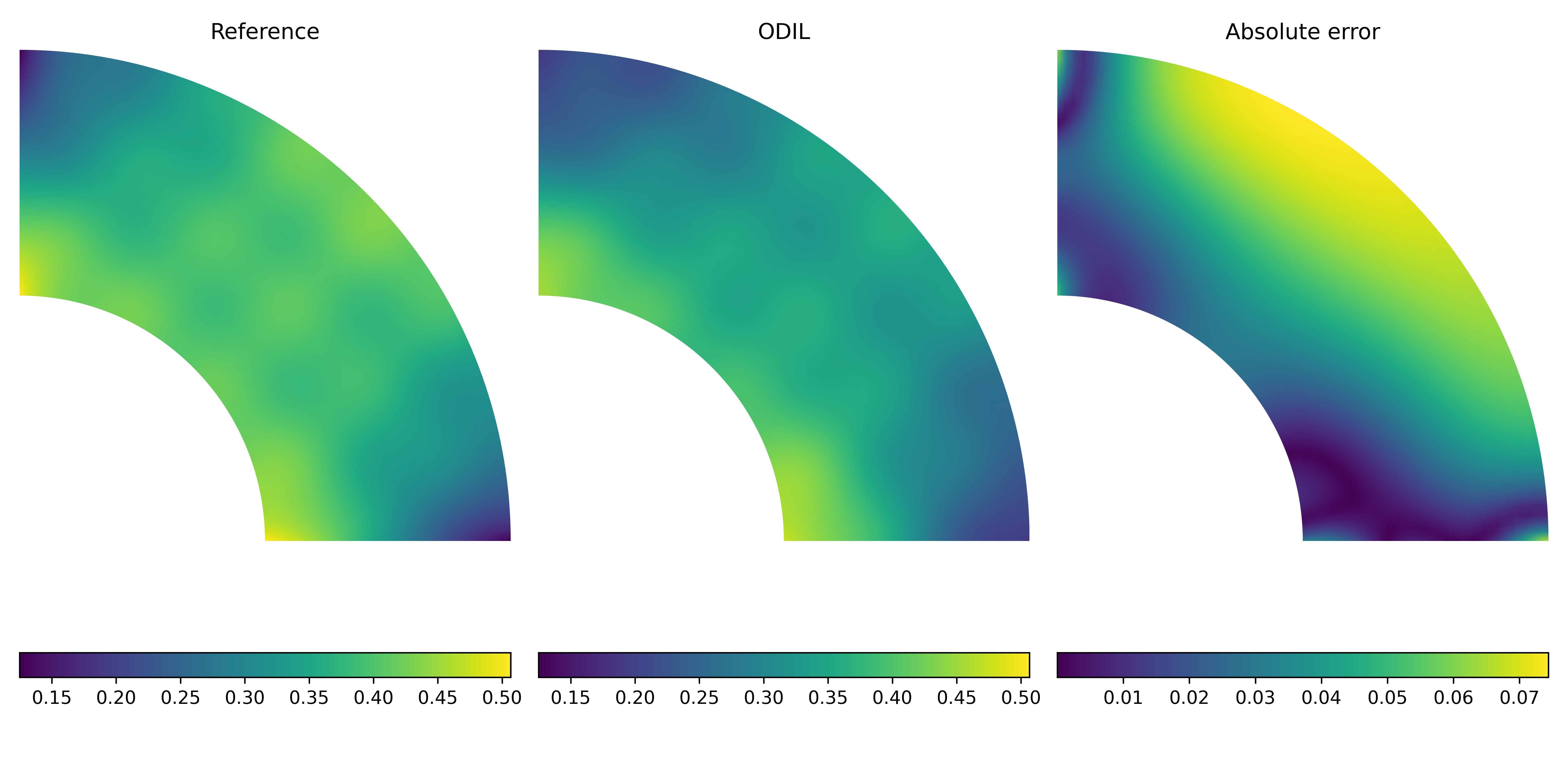} \\
	\caption{Example 3.1.1: Reference (left) and reconstructed solution (middle) computed with spline-based ODIL. Point-wise absolute errors (right) between the two solutions.}\label{fig:cylinder_plots}
\end{figure}

To solve the inverse problem, the optimization is performed with the Adam optimizer over 100000 epochs. The initial learning rate is $10^{-3}$, while the latter is reduced by half if no improvement is made for 10 consecutive iterations, and its minimal value is $10^{-4}$. The data term in the loss function is scaled using $\lambda_{data}=10^{-4}$, while the initial guess for the solution is zero. To assess the method on noisy data, we apply uniform Gaussian noise of magnitude $\sigma=0.01$. The CPU time to solve the inverse problem with the above setup is $\approx 8.5$ minutes. Figure~\ref{fig:results_cylinder} depicts the decay of the loss and error with respect to the reference solution over increasing number of epochs. The error in Figure~\ref{fig:error_cylinder} is the root-mean-square error (RMSE) with respect to the reference solution. The loss function reaches values of the order $10^{-7}$, while the error is of the order $10^{-2}$. We remark that the  results do not converge to machine precision, since the imposed noisy measurements are not consistent with the Poisson equation. Figure~\ref{fig:cylinder_plots} depicts the comparison of the reconstructed solution with the reference solution and the absolute difference between the two solutions. We observe that spline-based ODIL produces a solution that is qualitatively comparable to the reference solution, and the absolute error is on the order of $10^{-2}$.

\begin{figure}[!h]
	%     \centering
	\begin{subfigure}[b]{0.49\textwidth}
		\centering
		\includegraphics[width=\textwidth]{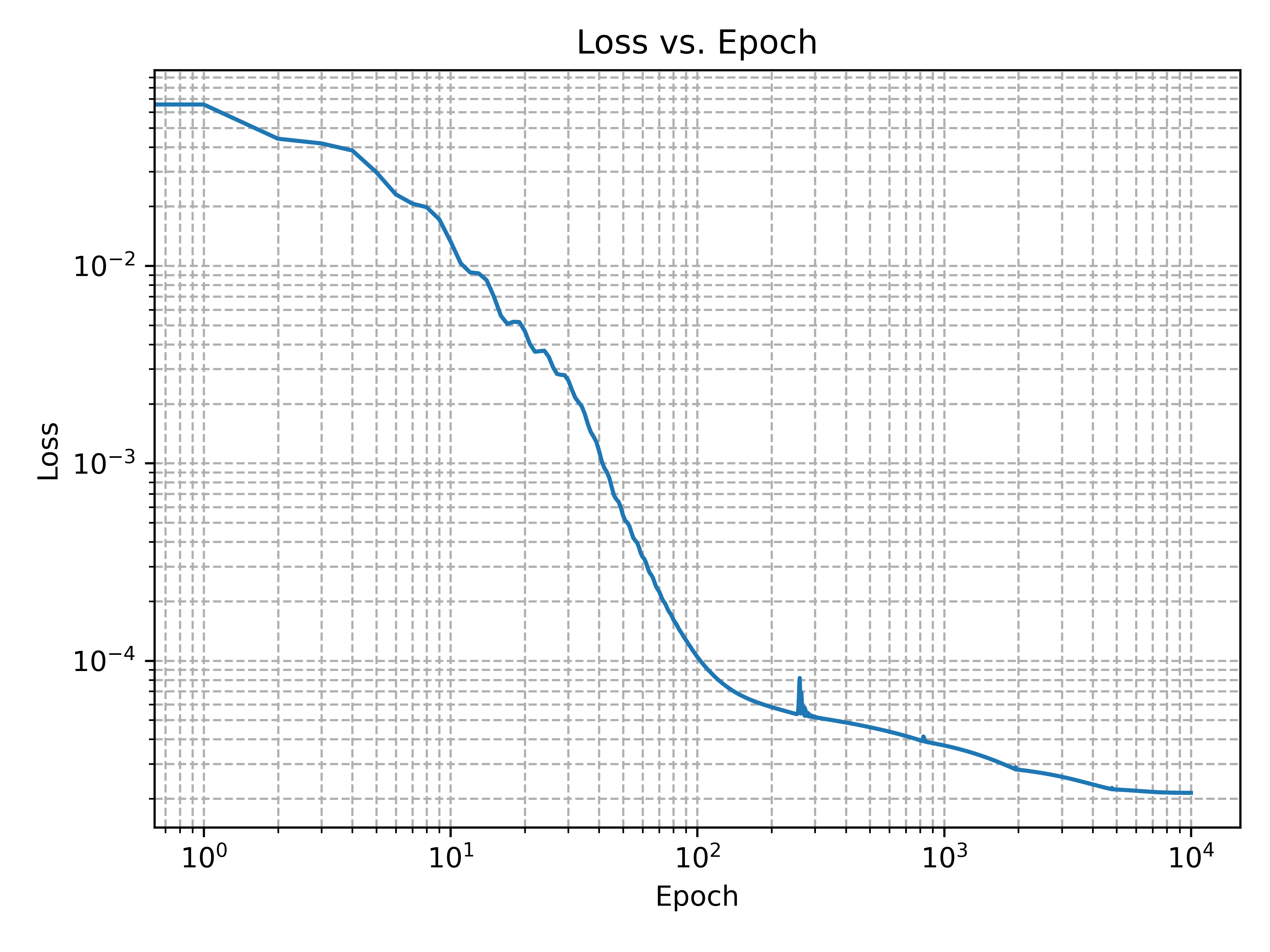}
		\caption{Loss decay}
		\label{fig:loss_cylinder_mg}
	\end{subfigure}
	%     \hfill
	\begin{subfigure}[b]{0.49\textwidth}
		\centering
		\includegraphics[width=\textwidth]{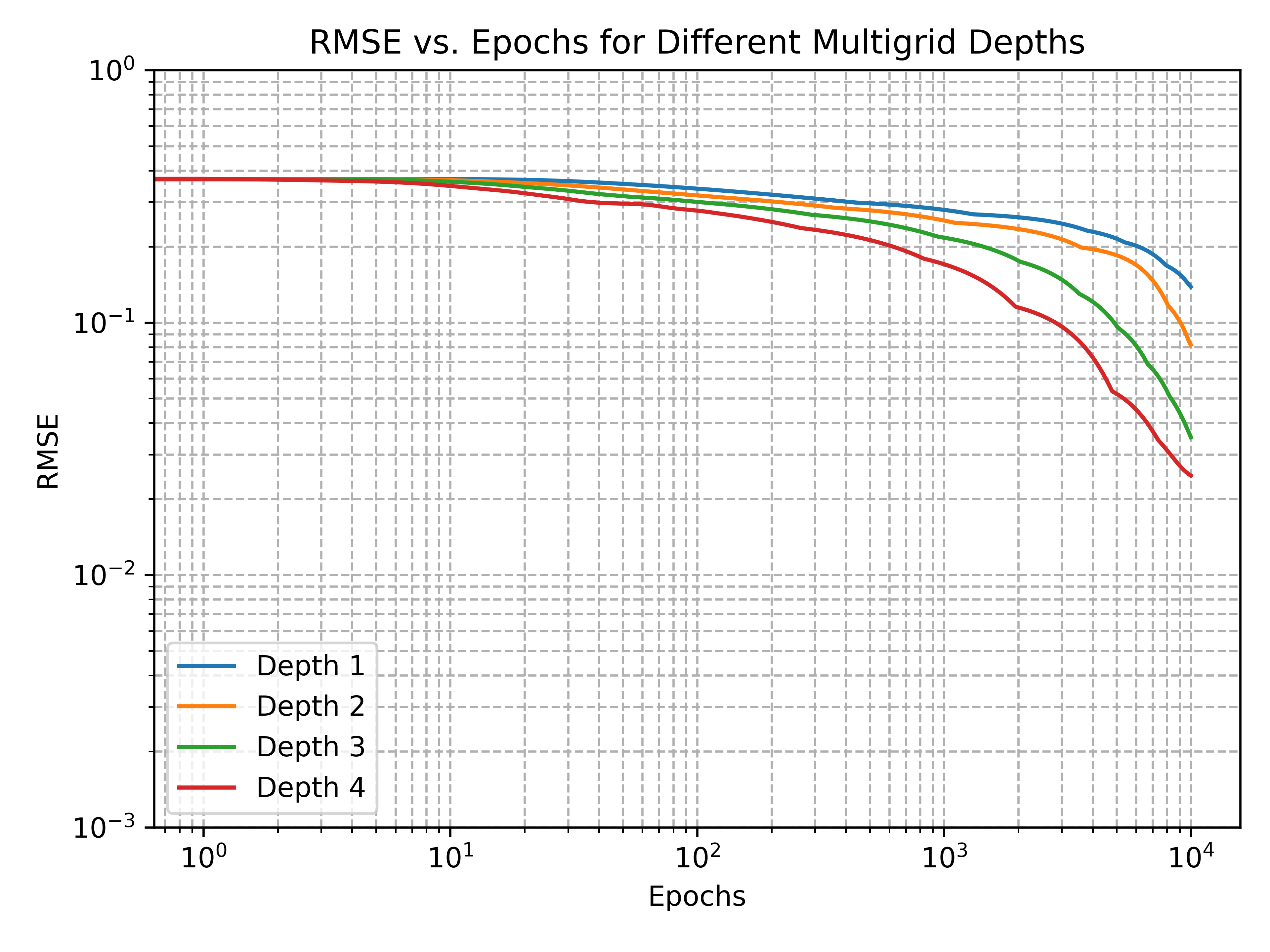}
		\caption{Error analysis}
		\label{fig:error_cylinder_mg}
	\end{subfigure}
	\caption{Example 3.1.1: Loss decay and RMSE vs.\ number of epochs for the solution of the inverse problem using spline-based ODIL with Adam.}
	\label{fig:results_cylinder_mg}
\end{figure}

\begin{figure}[!h]
	\centering
	\includegraphics[width=1.0\textwidth]{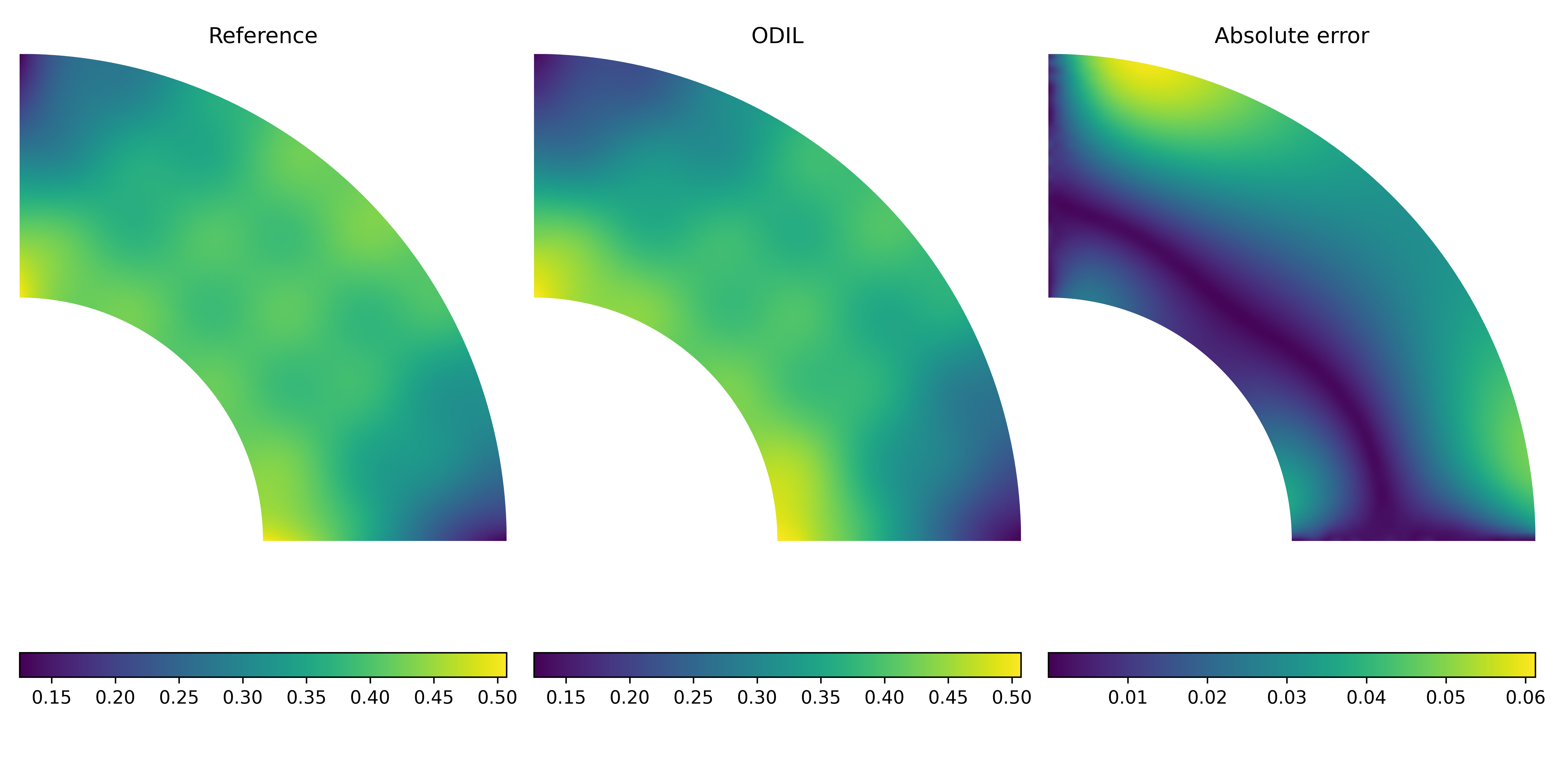} \\
	\caption{Example 3.1.1: Reference (left) and reconstructed solution (middle) computed with multigrid spline-based ODIL. Point-wise absolute errors (right) between the two solutions.}\label{fig:cylinder_plots_mg}
\end{figure}

Next, we evaluate the method using the spline-based multigrid. For this purpose, we employ an initial discretization with cubic $C^2$-continuous B-splines and a mesh with 32 elements per direction, which results in $\mathcal{N}_h=1225$ degrees of freedom. The reference solution is computed numerically based on this discrete problem. We consider the multigrid decomposition with four levels, i.e. 32, 16, 8, 4 elements per parametric direction. To solve the inverse problem, we employ the Adam optimizer over 10000 epochs. The initial learning rate is set to $10^{-2}$, while it is reduced by half if no progress is made for 10 consecutive iterations and its minimal value is $10^{-4}$. The data term in the loss function is scaled as $\lambda_{data}=1$. Similar to the previous case, we impose the boundary condition on $N_{data}=50$ randomly selected points that are placed on the Dirichlet boundary $\Gamma_D$ and apply uniform Gaussian noise of magnitude $\sigma=0.01$. The CPU time to solve the inverse problem with the above setup using the multigrid decomposition for different levels is $\approx 2$ minutes. Note that the initial mesh is coarser than in the previous test case. Figure~\ref{fig:results_cylinder_mg} shows the decay of the loss and the error with respect to the reference solution for each level over increasing number of epochs. We remark that the loss in Figure~\ref{fig:loss_cylinder_mg} refers to the final level ($4 \times 4$ elements) and the error in Figure~\ref{fig:error_cylinder_mg} is the RMS error with respect to the reference solution. It can be observed that the loss reaches values on the order of $10^{-5}$, while the error reaches values of about $10^{-2}$ at the final level. The results indicate that the error decays faster with an increasing number of levels, and the error is one order of magnitude lower at the final level compared to the initial configuration without multigrid. Figure~\ref{fig:cylinder_plots_mg} depicts the reconstructed solution and the absolute error with respect to the reference solution. The comparison indicates a good qualitative agreement and an absolute error of $10^{-2}$.

\subsubsection{Multi-patch geometry}\label{sec3.1.2}
\begin{figure}[!h]
	\centering
	\includegraphics[width=0.8\textwidth]{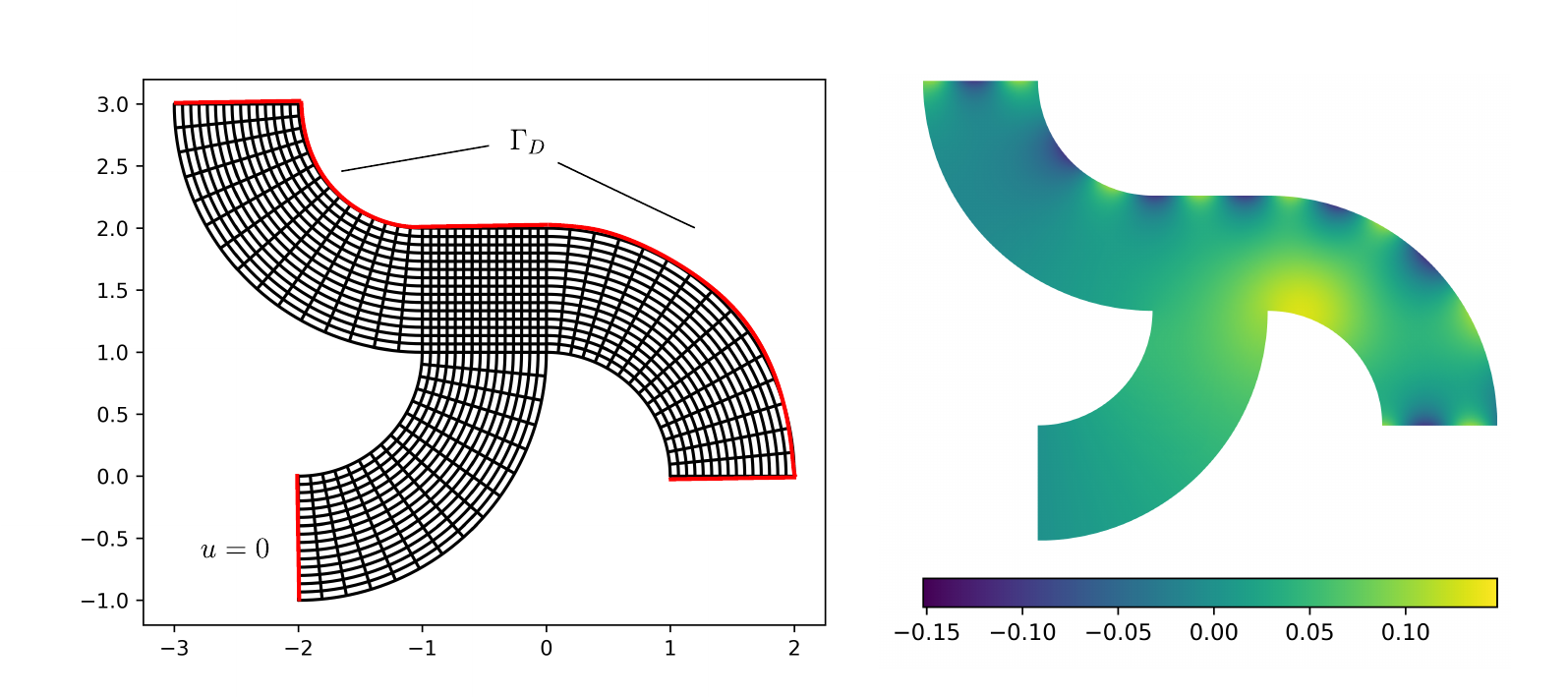} \\
	\caption{Example 3.1.2: Geometry and reference solution of the multi-patch geometry.}\label{fig:multipatch}
\end{figure}

In this example, we evaluate the method by reconstructing the Poisson equation on a multi-patch geometry. We consider a two-dimensional domain, as shown in Figure~\ref{fig:multipatch}. We impose non-homogeneous Dirichlet boundary conditions with $g = 0.1 \sin(8x)$. The right-hand side is a two-dimensional Gaussian distribution with $f= e^{-5((x-0.3)^2+(y-1)^2)}$. The geometry is composed by four patches and is discretized with cubic $C^2$-continuous B-splines. The mesh consists of 15 elements per parametric direction of each patch resulting in $\mathcal{N}_h=1242$ degrees of freedom. The reference solution is constructed numerically based on the above discretization of the problem at hand.

In the following, we consider the inverse problem of reconstructing the solution of the Poisson equation from sparse, noisy measurements. We seek a solution that takes known values $\{U_j\}_{j=1}^{N_{data}}$ in a finite set of measurement points for $j=1,\dots,N_{data}$. In this example, we impose the reference solution at $N_{data}=150$ randomly selected points placed in the interior of the domain. The loss function consists of terms for the discretized squared residual of the equation, the boundary condition, and the known values at the measurement points as follows:
\begin{equation}
\mathcal{L}_h(\mathbf{u}_h) = \sum_{\Omega}({\bf{A}}_h{\bf{u}}_h - {\bf{f}}_h)^2 + \sum_{\Gamma_D}({\bf{u}}_h - {\bf{g}}_h)^2 + \frac{\lambda_{data}}{N_{data}} \sum_{i=1}^{\mathcal{N}_h} (\chi_i({\bf{u}}_{h,i} - U_i))^2.
\end{equation}
In a similar manner to the example in Section~\ref{sec3.1.1}, we assume  that the set of measurement points is a subset of the control points. If a control points coincides with a measurement point we set $U_j=U_i$ and the mask field as $\chi_i=1$. 

\begin{figure}[!h]
	%     \centering
	\begin{subfigure}[b]{0.49\textwidth}
		\centering
		\includegraphics[width=\textwidth]{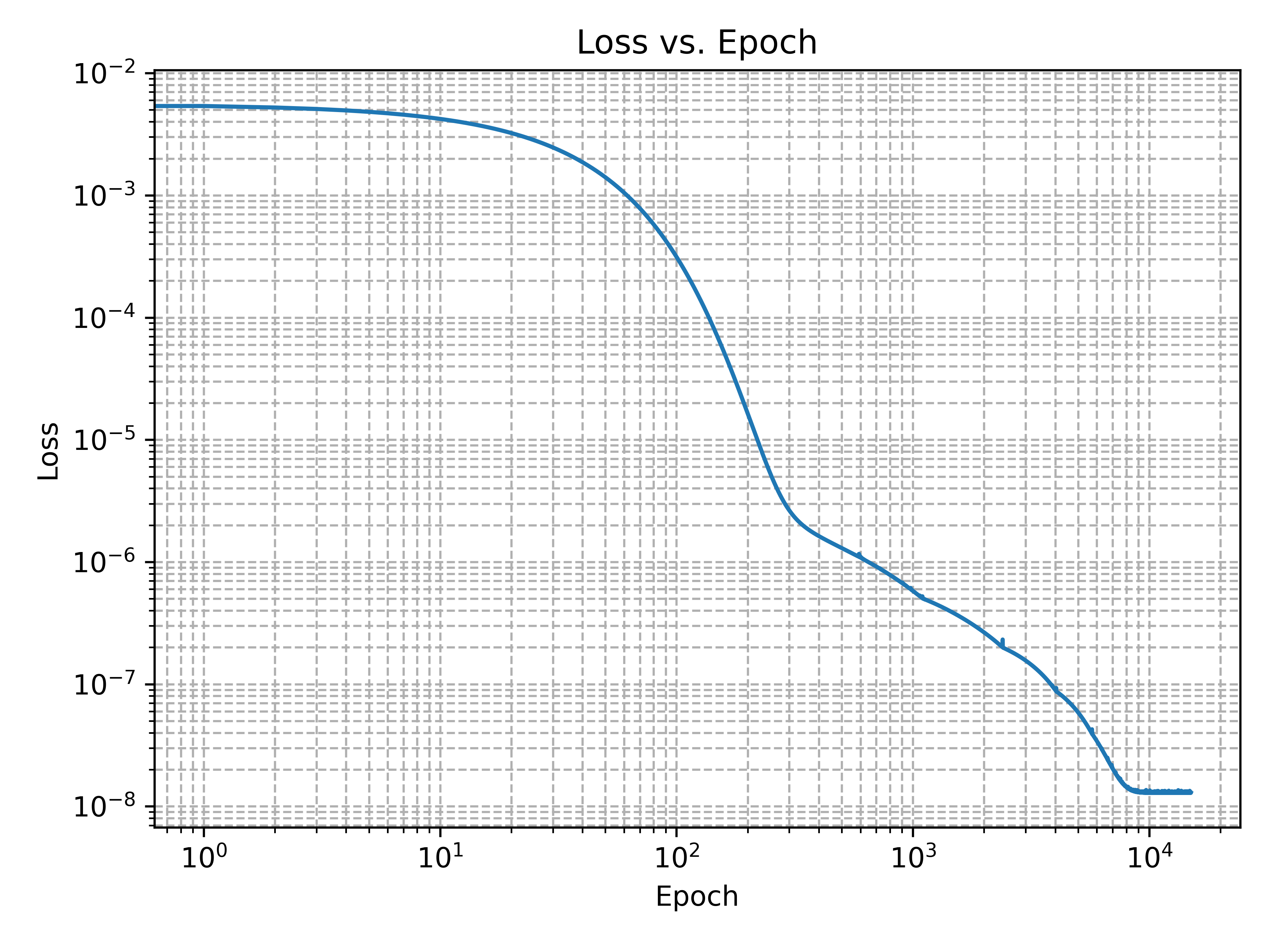}
		\caption{Loss decay}
		\label{fig:loss_multipatch}
	\end{subfigure}
	%     \hfill
	\begin{subfigure}[b]{0.49\textwidth}
		\centering
		\includegraphics[width=\textwidth]{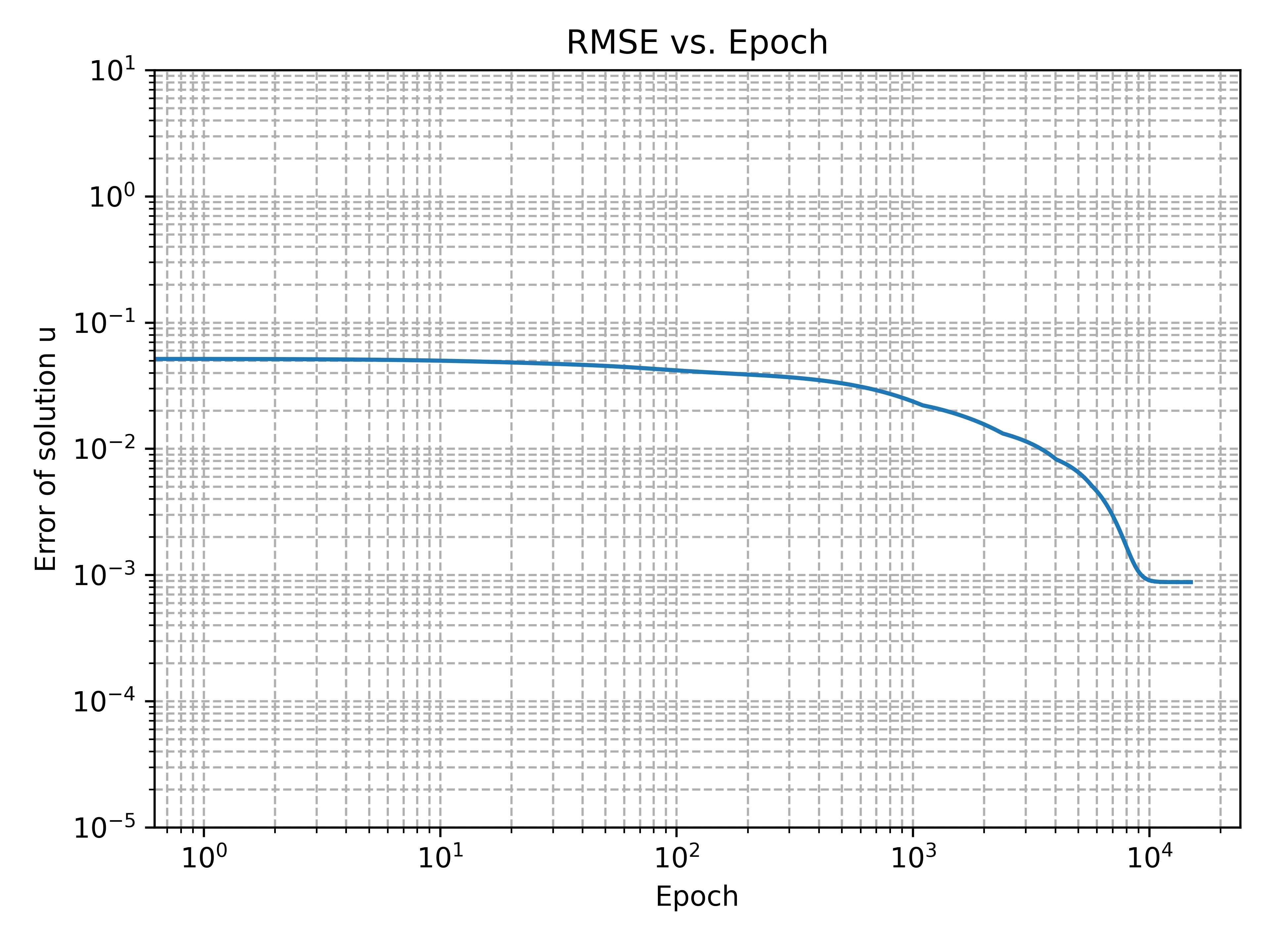}
		\caption{Error analysis}
		\label{fig:error_multipatch}
	\end{subfigure}
	\caption{Example 3.1.2: Loss decay and RMSE vs.\ number of epochs for the solution of the inverse problem using spline-based ODIL with Adam.}
	\label{fig:results_multipatch}
\end{figure}

\begin{figure}[!h]
	%     \centering
	\begin{subfigure}[b]{0.49\textwidth}
		\centering
		\includegraphics[width=\textwidth]{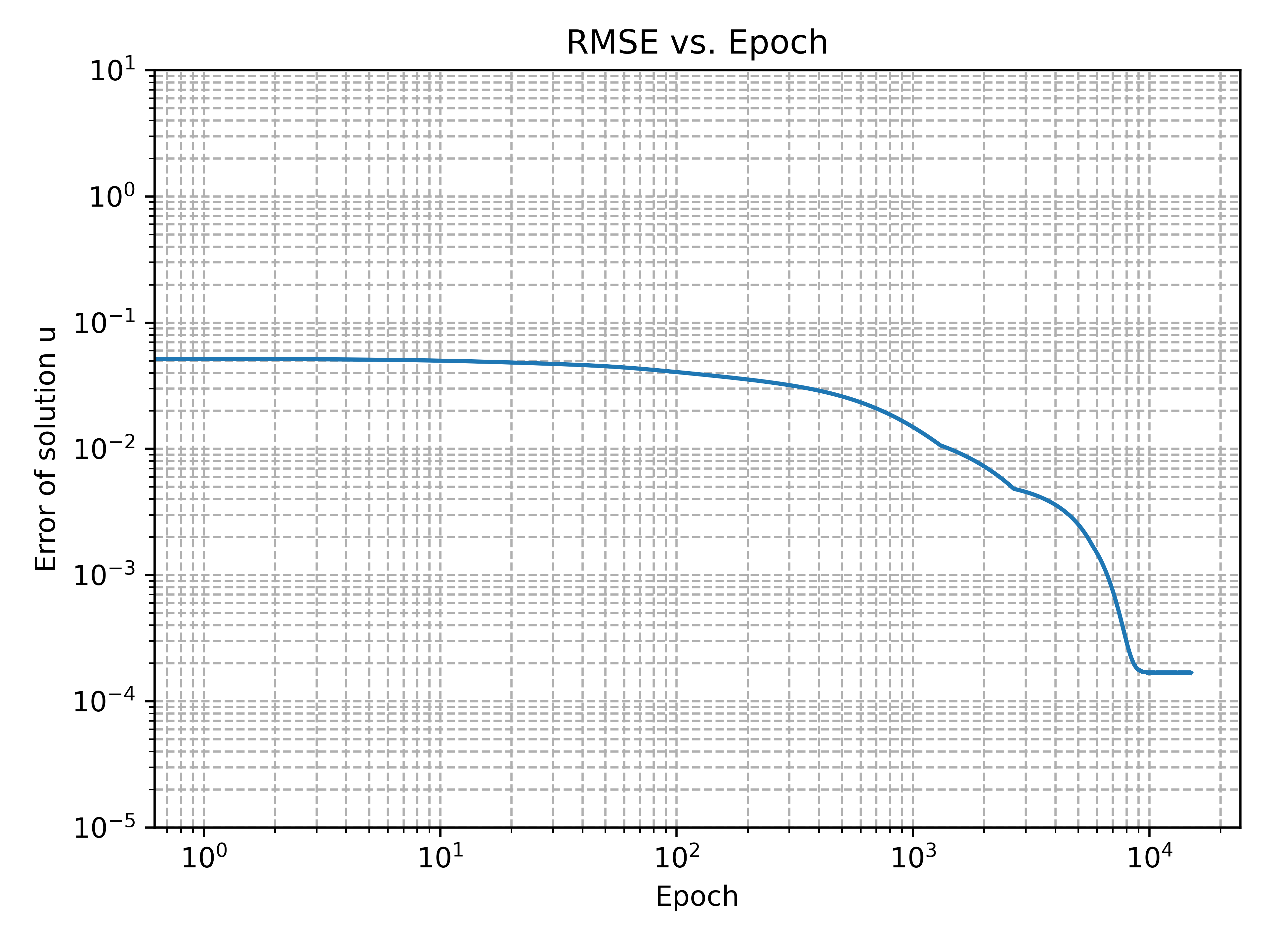}
		\caption{Error analysis for $\sigma=0.01$}
		\label{fig:error_multipatch_0.01}
	\end{subfigure}
	%     \hfill
	\begin{subfigure}[b]{0.49\textwidth}
		\centering
		\includegraphics[width=\textwidth]{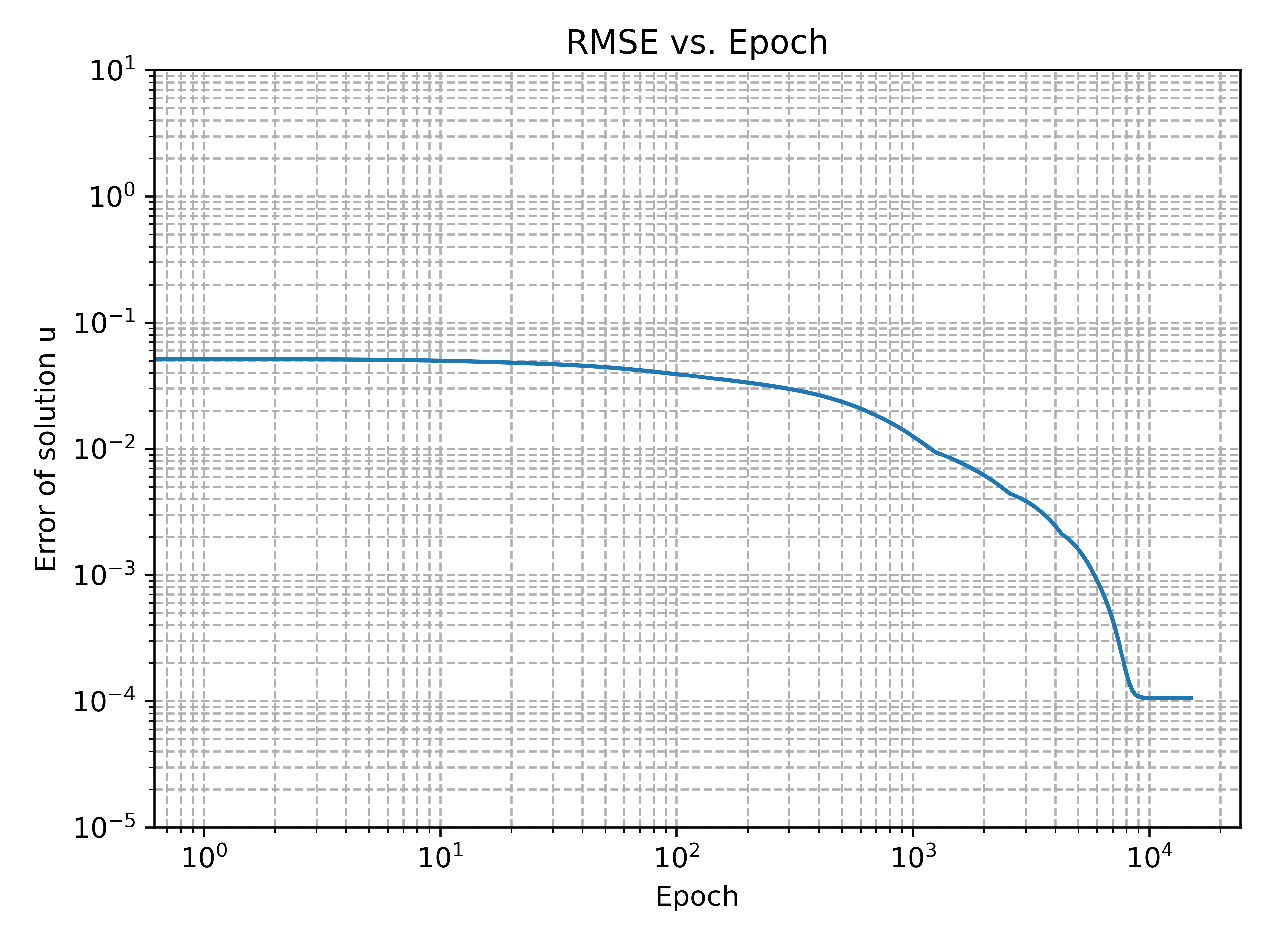}
		\caption{Error analysis for $\sigma=0.005$}
		\label{fig:error_multipatch_0.005}
	\end{subfigure}
	\caption{Example 3.1.2: RMSE vs.\ number of epochs for a) $\sigma=0.01$, $N_{data}=100$, $\lambda_{data}=10^{-2}$ and b) $\sigma=0.005$, $N_{data}=50$, $\lambda_{data}=10^{-1}$.}
	\label{fig:noise_multipatch}
\end{figure}

\begin{figure}[!h]
	%     \centering
	\begin{subfigure}[b]{0.33\textwidth}
		\centering
		\includegraphics[width=\textwidth]{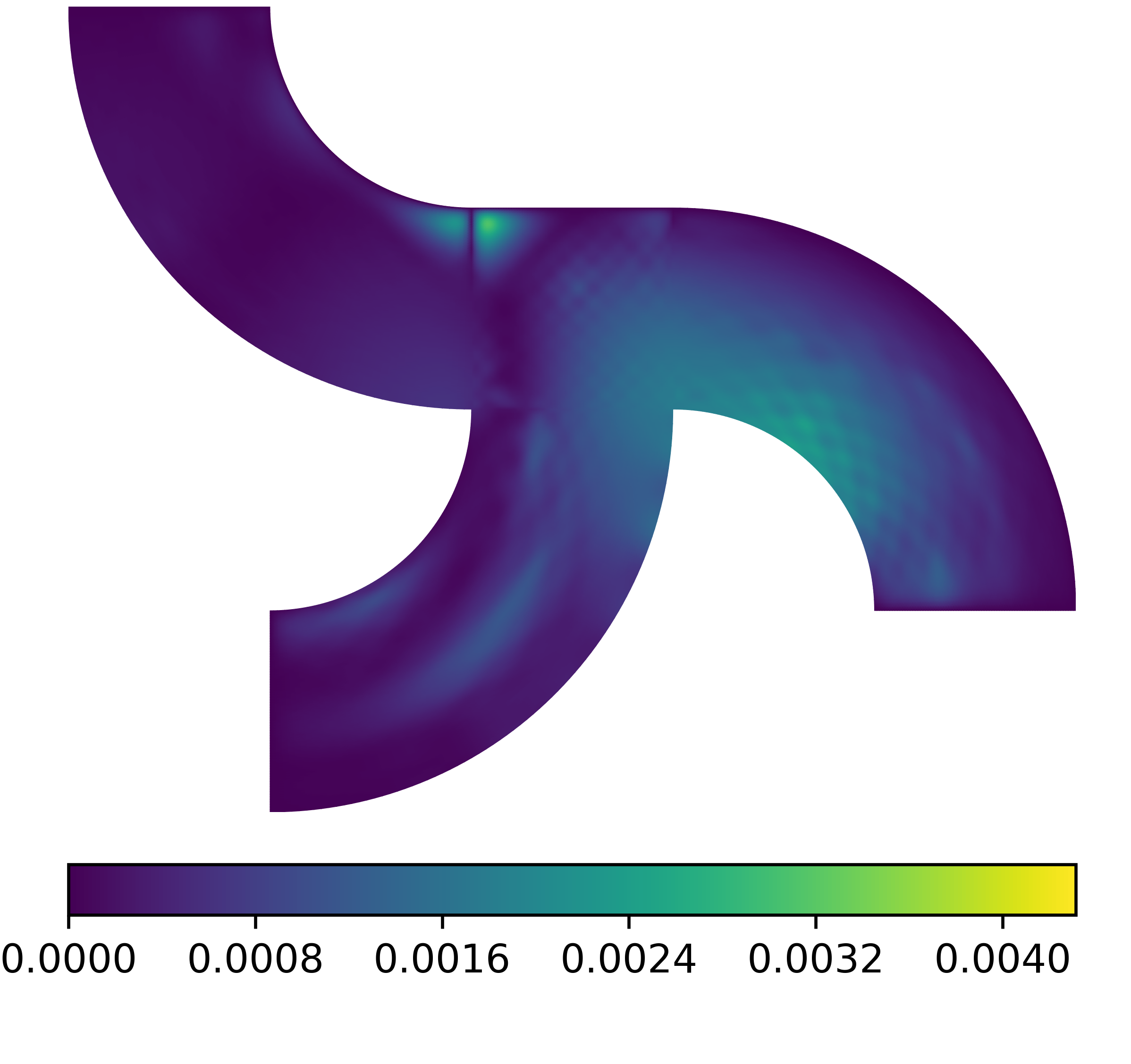}
		\caption{Absolute error for $\sigma=0.1$}
		\label{fig:absolute_multipatch_0.1}
	\end{subfigure}
	%     \hfill
	\begin{subfigure}[b]{0.33\textwidth}
		\centering
		\includegraphics[width=\textwidth]{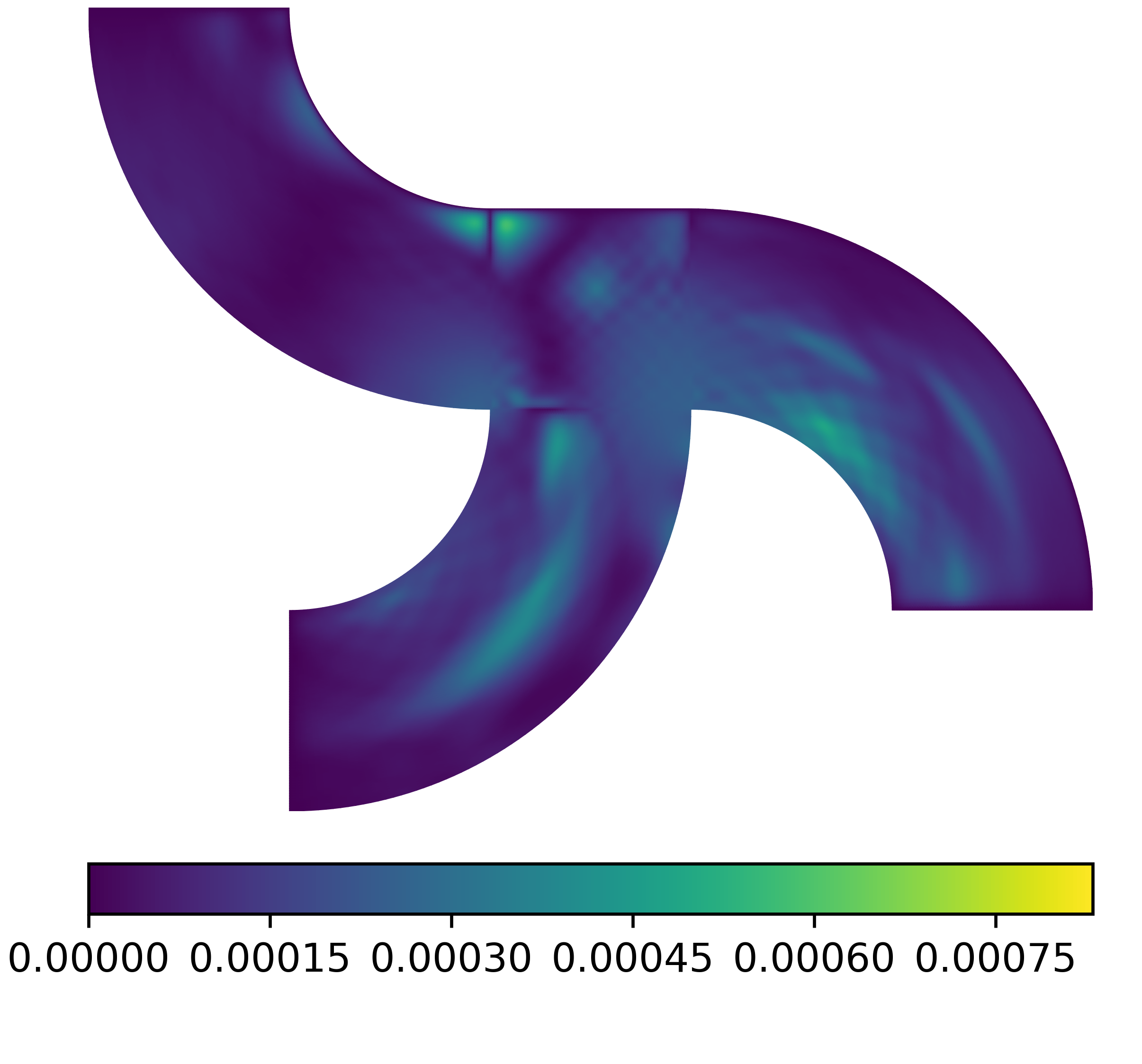}
		\caption{Absolute error for $\sigma=0.01$}
		\label{fig:absolute_multipatch_0.01}
    \end{subfigure}
    \begin{subfigure}[b]{0.33\textwidth}
		\centering
		\includegraphics[width=\textwidth]{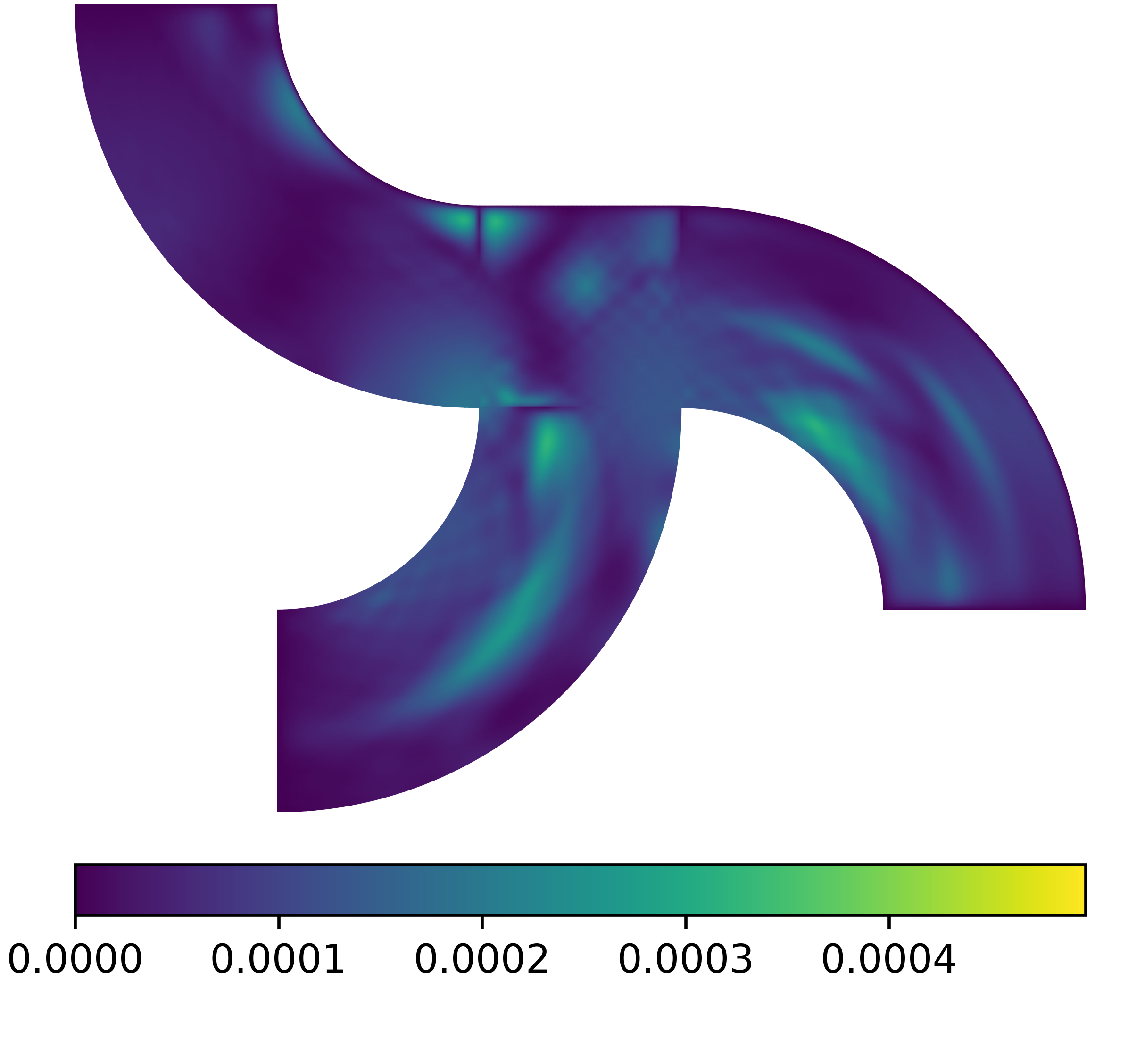}
		\caption{Absolute error for $\sigma=0.005$}
		\label{fig:absolute_multipatch_0.005}
	\end{subfigure}
	\caption{Example 3.1.2: Point-wise absolute errors between reference and reconstructed solution for a) $\sigma=0.1$, $N_{data}=150$, $\lambda_{data}=10^{-3}$, b) $\sigma=0.01$, $N_{data}=100$, $\lambda_{data}=10^{-2}$ and c) $\sigma=0.005$, $N_{data}=50$, $\lambda_{data}=10^{-1}$.}
	\label{fig:plots_multipatch}
\end{figure}

To solve the inverse problem, we employ Adam with an initial learning rate of $10^{-3}$ and a scheduler to reduce the learning rate once the loss stops decreasing. The data term within the loss function is scaled with $\lambda_{data}=10^{-3}$. The measurements are imposed by perturbing 
the reference solution with uniform Gaussian noise of magnitude $\sigma=0.1$. Figure~\ref{fig:results_multipatch} shows the decay of the loss and the RMS error with respect to the reference solution for increasing number of epochs. In addition, Figure~\ref{fig:noise_multipatch} depicts the RMS error for different levels of noise. We observe, that with decreasing level of noise less measurements are required to achieve a comparable or higher level of accuracy. Furthermore, the constant $\lambda_{data}$ that describes the importance of fitting the data with respect to satisfying the equation decreases with increasing level of noise. Note that the loss reaches lower values of $10^{-10}$ in these cases. Finally, Figure~\ref{fig:plots_multipatch} depicts the point-wise absolute errors between the reconstructed solution and  the reference solution. It can be observed that the error increases up to one order of magnitude with increasing level of noise. We also observe that the error grows around patch interfaces, which can be attributed to discontinuous gradients due to the $C^0$-continuity at the interfaces of the multi-patch structure. The continuity can be increased as for example in \cite{Cottrell2007,Kapl2017,Kapl2017b}.

\subsection{Linear elasticity}\label{sec3.2}
 We consider an isotropic solid $\Omega\subset \mathbb{R}^d$ with elastic deformations described in terms of the unknown displacement field $\boldsymbol{u}$, a stress tensor $\boldsymbol{\sigma}$, a small strain tensor $\boldsymbol{\varepsilon}$, and the body force vector ${\bm{f}}$. The Dirichlet and Neumann part of the boundary of the domain $\partial{\Omega}$ are given as $\Gamma_{D}$ and $\Gamma_{N}$, respectively, while $\boldsymbol{n}$ is the outward unit normal to the boundary $\partial{\Omega}$. For simplicity, homogeneous Neumann and Dirichlet boundary conditions are assumed. The continuous formulation of the problem in strong form reads: find $\boldsymbol{u} \in [H_{0,{\Gamma_D}}^1(\Omega)]^d$ such that
\begin{equation}\label{eq24}
	\begin{cases}
		- \text{div} (\boldsymbol{\sigma}) &= {\bm{f}} \qquad \qquad \qquad \qquad \qquad \ \text{in} \ \Omega \\
		\qquad \ \ \boldsymbol{\sigma}(\boldsymbol{u}) &= 2{\mu}\boldsymbol{\varepsilon}(\boldsymbol{u}) +  {\lambda}(\text{div} (\boldsymbol{u}))\boldsymbol{I} \qquad \quad \text{in} \ \Omega \\
		\qquad \ \ \boldsymbol{\varepsilon}(\boldsymbol{u}) &= \displaystyle \frac{1}{2}(\nabla{\boldsymbol{u}} + (\nabla{\boldsymbol{u}})^T) \ \qquad \quad \quad \ \  \text{in} \ \Omega \\
		\qquad \ \  \boldsymbol{u} &= \boldsymbol{0} \qquad \qquad \qquad \qquad \qquad \ \ \text{on} \ \Gamma_D \\
		\qquad \ \ \boldsymbol{\sigma}(\boldsymbol{u})\cdot{\boldsymbol{n}} &= \bm{0} \qquad \qquad \qquad \qquad \qquad \ \  \text{on} \ \Gamma_{N}. 
	\end{cases}
\end{equation}
Here, the Lam\'e coefficients ${\mu}$ and ${\lambda}$ can be expressed with respect to the Young's modulus $E$ and Poisson's coefficient $\nu$ as 
\begin{equation}\label{eq25}
	{\mu}= \frac{E}{2(1+\nu)}, \qquad {\lambda}= \frac{E\nu}{(1+\nu)(1-2\nu)}.
\end{equation}
The discrete weak formulation of the problem in Equation~\eqref{eq24} is expressed in a similar manner following Equation~\eqref{eq2}: find $\boldsymbol{u}_h \in V_h$ such that 
\begin{equation}\label{eq26}
	a(\boldsymbol{u}_h,\boldsymbol{v}_h) = f(\boldsymbol{v}_h), \qquad \forall \boldsymbol{v}_h \in V_h,
\end{equation}
where $V_h \subset [H_{0,\Gamma_D}^1(\Omega)]^d$ is a finite-dimensional vector subspace. Then the parameterized bilinear form $a(\cdot,\cdot)$ is given as:
\begin{equation}\label{eq27a}
	%\begin{aligned}
	a(\boldsymbol{u}_h,\boldsymbol{v}_h) = \int_{{\Omega}} 2{\mu} \boldsymbol{\varepsilon}(\boldsymbol{u}_h) : \boldsymbol{\varepsilon}(\boldsymbol{v}_h) \, \textrm{d}\Omega + \int_{{\Omega}} {\lambda} \text{div}(\boldsymbol{u}_h) \text{div}(\boldsymbol{v}_h) \, \textrm{d}\Omega, 
	%\end{aligned}
\end{equation}
and the linear functional $f(\cdot)$ reads:
\begin{equation}\label{eq27b}
	%\begin{aligned}
	f(\boldsymbol{v}_h) = \int_{{\Omega}} {\bm{f}}\cdot \boldsymbol{v}_h \, \textrm{d}\Omega.
	%\end{aligned}
\end{equation}

\subsubsection{2D elastic plate}\label{sec3.2.1}
In this example, we assess the method by reconstructing unknown material properties of a linear elastic plate. The geometry of the plate is a unit square $\Omega=[0,1]^2$, while homogeneous Dirichlet boundary conditions are imposed on all edges. For this example, the Young's modulus will be reconstructed from noisy measurements while Poisson's coefficient is $\nu=0.3$. The plate is discretized with quadratic $C^1$-continuous B-splines and 16 elements per direction resulting in $\mathcal{N}_h=648$ degrees of freedom. The reference solution is constructed numerically by setting $E=1.0$. The right-hand side is given as $\boldsymbol{f}=[f_x \ f_y]$, where $f_x=f_y=-(-({3\mu+\lambda})\text{sin}2\pi x \text{sin}2 \pi y + (\mu+\lambda) \text{cos}2 \pi x \text{cos} 2 \pi y) 2 \pi ^2$. Note that the exact solution to the problem is $\boldsymbol{u}^{ex}=[u_x^{ex} \ u_y^{ex}]$, where $u_x^{ex}=u_y^{ex}=\text{sin}(2\pi x)\text{sin}(2\pi y)$. With this at hand, the relative mean squared error between the reference and the analytical solution is of the order of $10^{-8}$.

Next, we consider the inverse problem of reconstructing the solution of the elasticity equation and the unknown Young's modulus from noisy measurements. For this purpose, we impose the reference solution at $N_{data}=100$ randomly selected points placed in the interior of the plate. The loss function is comprised of the discretized squared residual of the equation, a term for the known values at the measurement points and a regularization term:
\begin{equation}
\mathcal{L}_h({\bf{u}}_h, E) = \lambda_{{PDE}} \left(\sum_{\Omega}({{\mu}(E}){\bf{A}}^{(1)}_h + {{\lambda}(E}){\bf{A}}^{(2)}_h){\bf{u}}_h - {\bf{f}}_h)^2\right) + \frac{\lambda_{data}}{N_{data}} \sum_{i=1}^{\mathcal{N}_h} (\chi_i({\bf{u}}_{h,i} - U_i))^2 +{\lambda_{reg}}(E - E_0)^2. 
\end{equation}
We remark that in case of constant material properties, the stiffness matrix admits an affine decomposition with respect to the Lam\'e coefficients and therefore it is split into two terms for the formulation of the loss function. Thus, the submatrices ${\bf{A}}^{(1)}_h$ and ${\bf{A}}^{(2)}_h$ are obtained after discretization and assembly of the operators corresponding to the first and second term of Equation~\ref{eq27a}, accordingly. For simplicity, the right-hand side is kept fixed in the loss function and set the same as for the reference solution. Moreover, the measurements are imposed in a similar manner to the previous examples. Since the solution is a vector field, we perform a random selection of points independently for each component of the vector field such that $N_{data}$ is the total number of selected points. To generate the measurements we employ the reference solution, while displacements at the measurement points are perturbed with noise. Moreover, $\lambda_{PDE}$ and $\lambda_{reg}$ are positive constants defining the importance of the PDE and regularization term, respectively. Here $E_0$ is the initial guess for the Young's modulus. In this example we impose the regularization term to prioritize material properties in the vicinity of the initial guess. 

\begin{figure}[!h]
	%     \centering
	\begin{subfigure}[b]{0.49\textwidth}
		\centering
		\includegraphics[width=\textwidth]{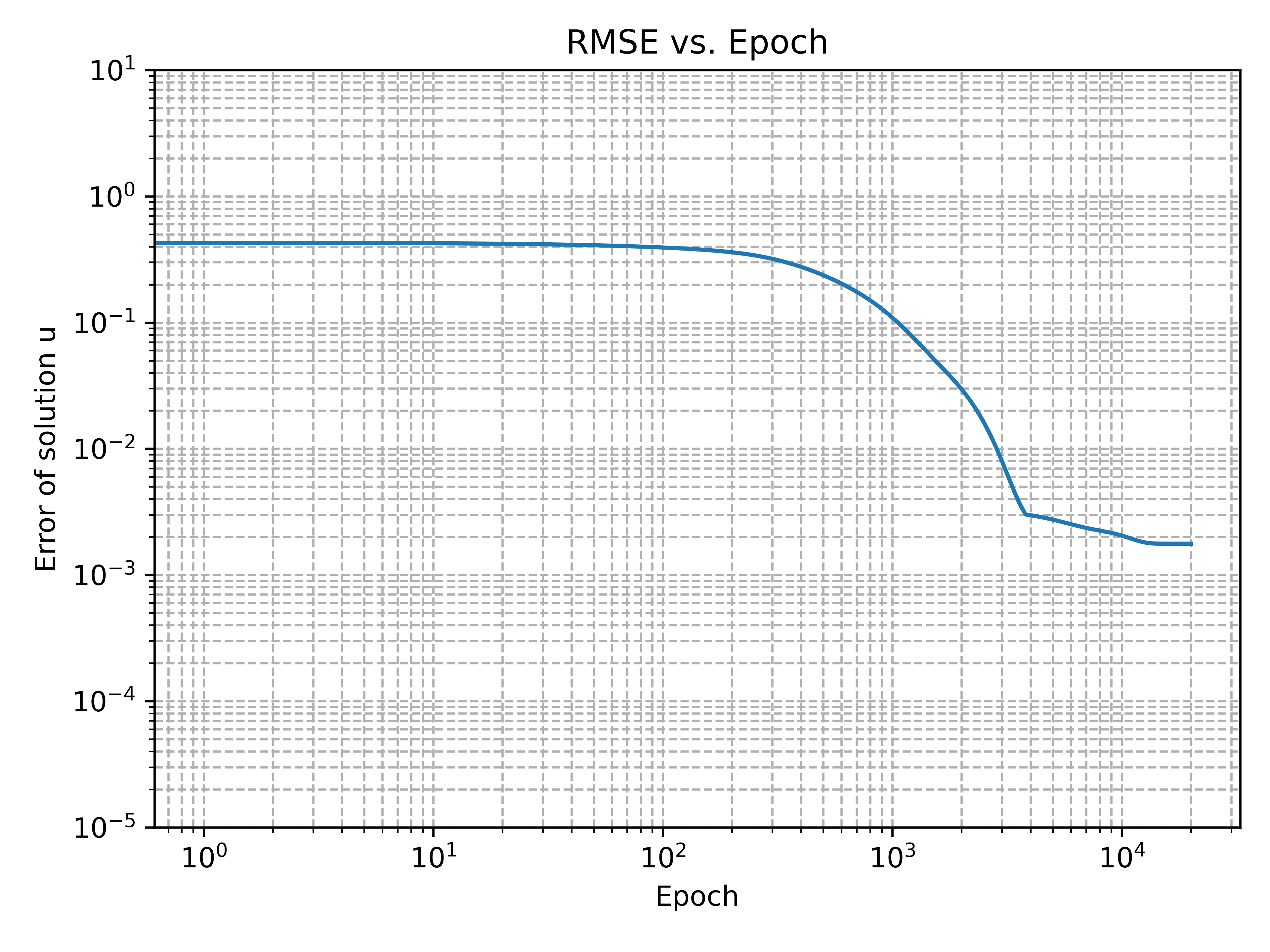}
		\caption{Error analysis solution}
		\label{fig:u_elastic}
	\end{subfigure}
	%     \hfill
	\begin{subfigure}[b]{0.49\textwidth}
		\centering
		\includegraphics[width=\textwidth]{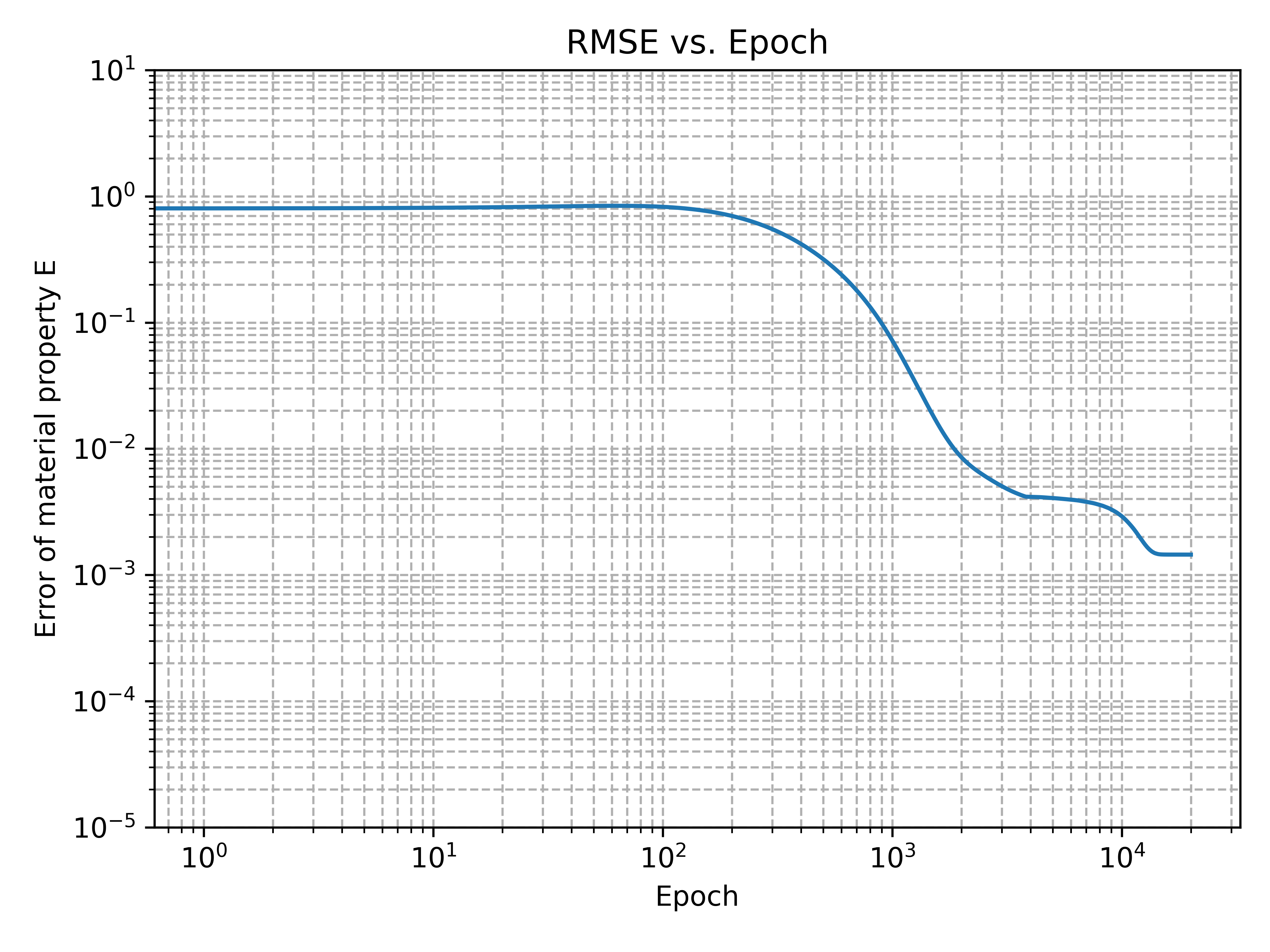}
		\caption{Error analysis Young's modulus}
		\label{fig:E_elastic}
	\end{subfigure}
	\caption{Example 3.2.1: RMSE decay vs.\ number of epochs for the solution of the inverse problem using spline-based ODIL with Adam.}
	\label{fig:error_elastic}
\end{figure}

\begin{figure}[!h]
	\centering
	\includegraphics[width=1.0\textwidth]{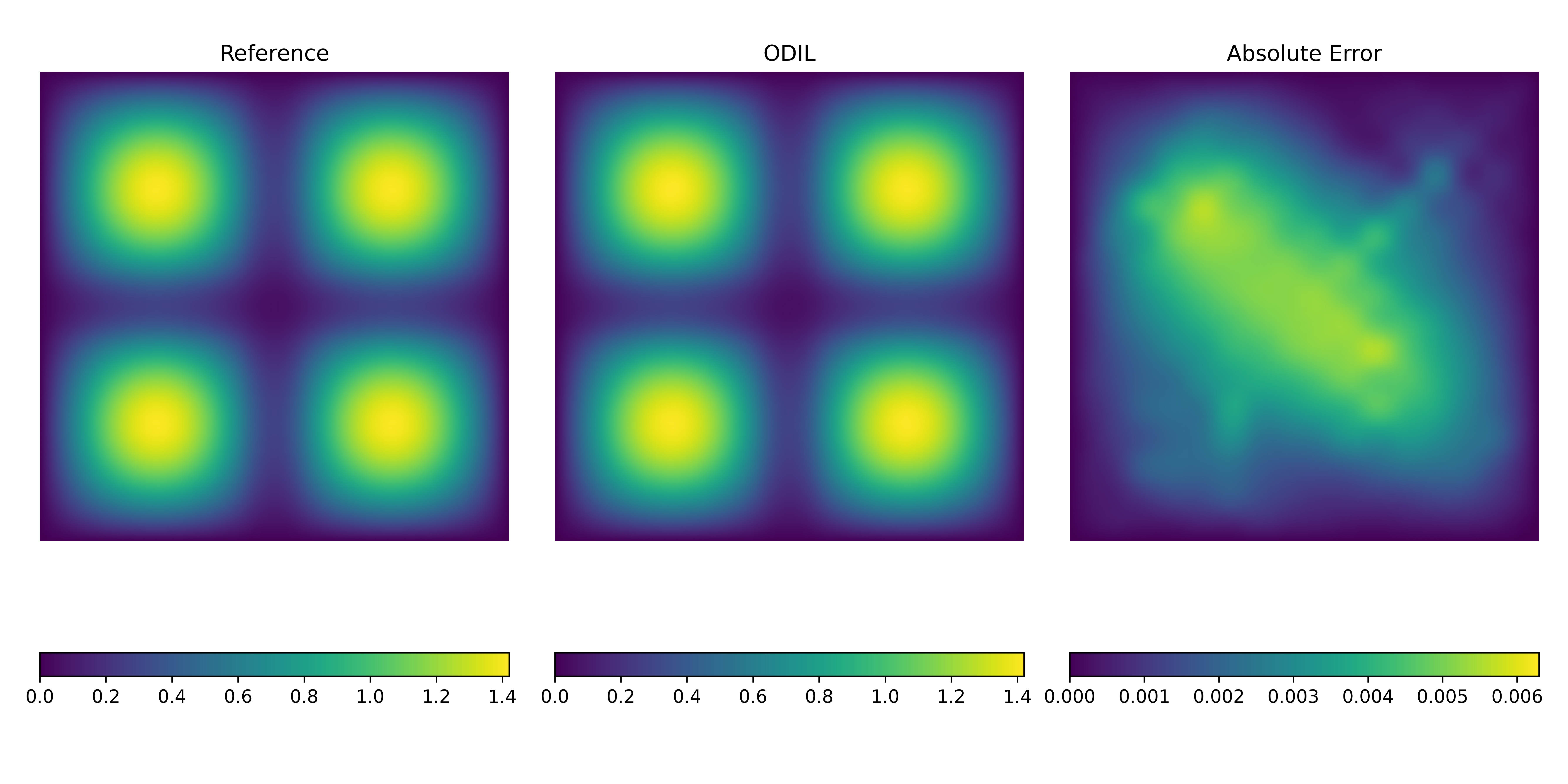} \\
	\caption{Example 3.2.1: Reference and reconstructed solution computed with spline-based ODIL. Point-wise absolute errors between the two solutions.}\label{fig:elastic_plots}
\end{figure}

To solve the inverse problem, we employ the Adam optimizer over 20000 epochs with an initial learning rate of $10^{-3}$. The learning rate is reduced by half if no improvement is made after 10 consecutive iterations with a minimal value of $10^{-4}$. The importance of each term in the loss function is defined by setting $\lambda_{PDE}=10^3$, $\lambda_{data}=1$ and $\lambda_{reg}=10^{-3}$. The initial guess for the Young's modulus is $E_0=0.2$ and for the solution it is zero. Note that the Young's modulus is constrained to be non-negative during the optimization process. To impose the measurements, we apply uniform Gaussian noise of magnitude $\sigma=0.1$. The CPU time to solve the inverse problem with the above setup is 40 seconds. Figure~\ref{fig:error_elastic} shows the RMS error of the reconstructed displacement solution and Young's modulus with respect to the reference solution and target Young's modulus of $E=1$. We observe that both quantities reach an accuracy of the order $10^{-3}$. Note that the loss also reaches values of $10^{-3}$. Figure~\ref{fig:elastic_plots} shows a qualitative comparison and the point-wise absolute error between the reconstructed and reference solution, which is in the order of $10^{-3}$. The shown field plots refer to the magnitude of the displacement vector and the magnitude of the difference vector, respectively. 

\begin{figure}[!h]
	%     \centering
	\begin{subfigure}[b]{0.49\textwidth}
		\centering
		\includegraphics[width=\textwidth]{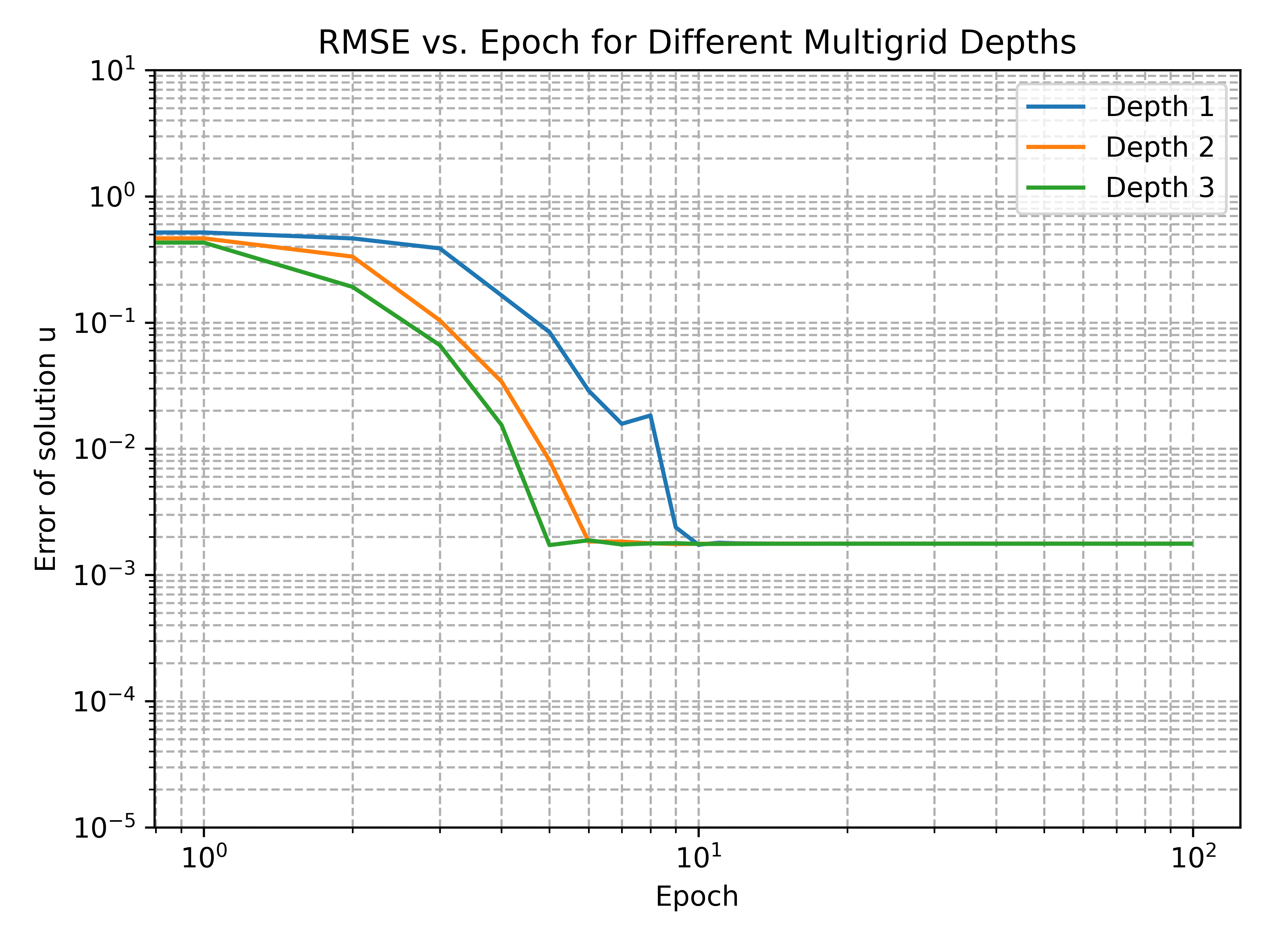}
		\caption{Error analysis of solution}
		\label{fig:u_elastic_mg}
	\end{subfigure}
	%     \hfill
	\begin{subfigure}[b]{0.49\textwidth}
		\centering
		\includegraphics[width=\textwidth]{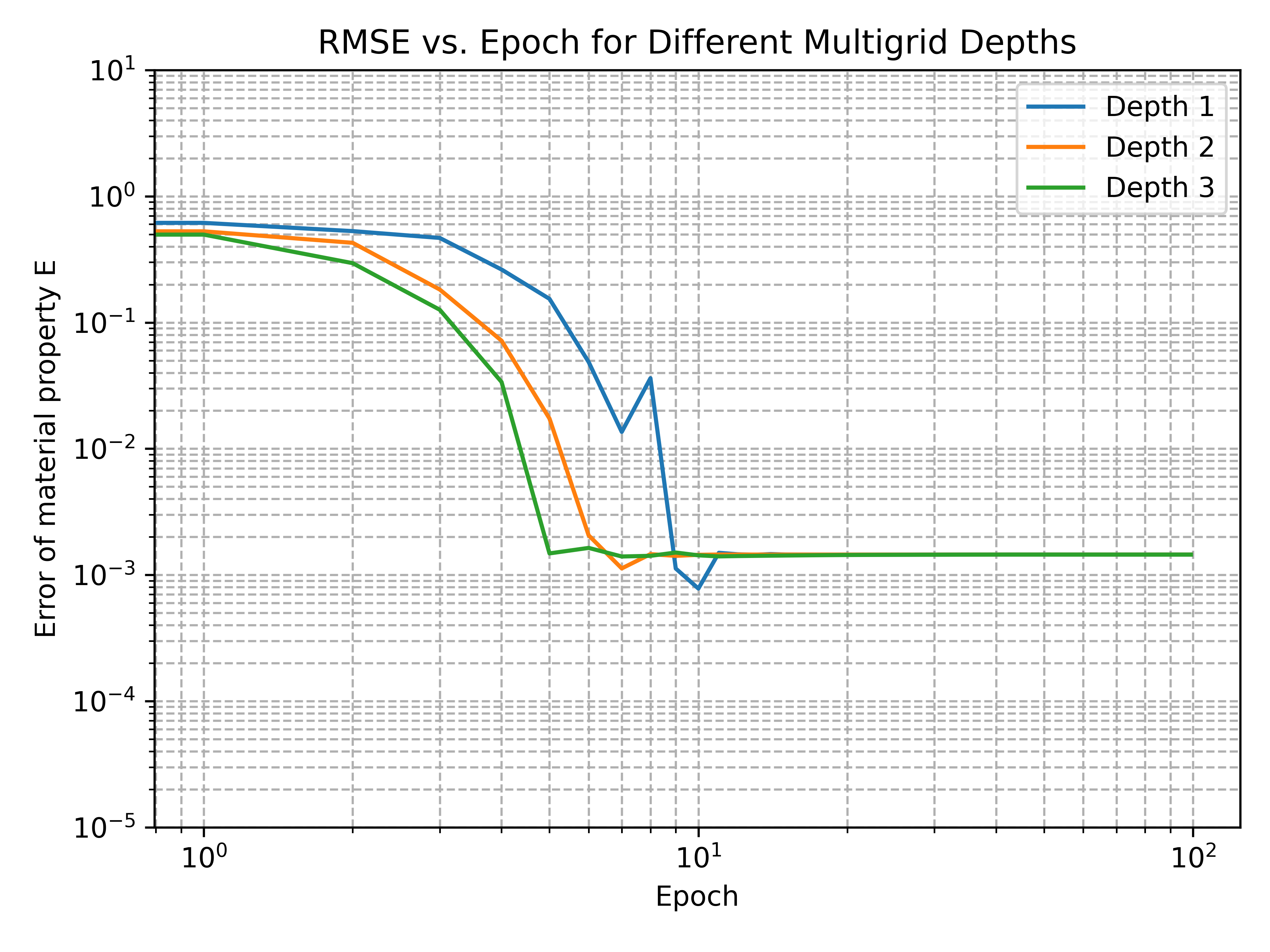}
		\caption{Error analysis Young's modulus}
		\label{fig:E_elastic_mg}
	\end{subfigure}
	\caption{Example 3.2.1: RMS error decay vs.\ number of epochs for the solution of the inverse problem using multigrid spline-based ODIL with LBFGS.}
	\label{fig:error_elastic_mg}
\end{figure}

Moreover, we assess the method using the multigrid decomposition. To this end, we use the above discretization as a starting point and employ three levels with 16,8,4 elements per parametric direction. To solve the problem we employ the LBFGS optimizer over 100 epochs with an initial learning rate of $10^{-3},10^{-2},10^{-1}$ for each level, accordingly. The learning rate is reduced by half if the loss stops decreasing after 10 consecutive iterations with a minimal value of $10^{-4}$. Each step of the optimizer is performed with up to 20 internal iterations and a strong Wolfe line search. The constants in the loss function are set as as in the previous case and the measurements are imposed in the same manner as before. Figure~\ref{fig:u_elastic_mg} shows the RMS errors for different depths for both the reconstructed solution and the unknown Young's modulus. It can be observed that the error has the same order of magnitude as in Figure~\ref{fig:error_elastic}, that is LBFGS reaches an error of $10^{-3}$. The decay is faster with the multigrid decomposition, while oscillations are alleviated by introducing additional multigrid levels as shown in Figure~\ref{fig:error_elastic_mg}. 

\subsubsection{3D Schoen gyroid}\label{sec3.2.2}
The last example illustrates the framework's capability in reconstructing unknown material properties for a 3D  gyroid. This geometry belongs to the family of triple periodic minimal surfaces (TPMS) and finds several applications in science and engineering, such as in material science and modelling of cellular structures. In the following the domain is generated implicitly through level-set functions and the benchmark is adopted from QUGaR \cite{QUGaR}. The domain is immersed in a Cartesian mesh, that is a hypercube $\Omega_0=[0,1]^3$. The domain $\Omega$ of the Schoen gyroid is defined implicitly with the following level-set function:
\begin{align}
\phi(x,y,z) = \sin(\alpha x) \cos(\beta y) + \sin(\beta y) \cos(\gamma z)
 + \sin(\gamma z) \cos(\alpha x).
\end{align}
Here $\alpha=4\pi$, $\beta=4\pi$, $\gamma=4\pi$, while two periods are considered along each parametric direction.
The Dirichlet boundary conditions are imposed by fixing the bottom face such that $\boldsymbol{u}=\bm{0}$. The right-hand side is set as $\boldsymbol{f}=[0,0,-1]$ for this example. The Cartesian background mesh in which we embed the domain $\Omega$ is discretized with $C^0$-continuous quadratic finite elements and 4 elements per parametric direction resulting in $\mathcal{N}_{h,0}=2187$, while the domain of interest $\Omega$ has $\mathcal{N}_h=2106$ degrees of freedom. Similar to the previous example, we aim to reconstruct the Young's modulus from noisy measurements. The Poisson's coefficient is fixed as $\nu=0.3$. For comparison, we employ a reference solution that is obtained numerically by setting $E=1.0$.

In order to impose the measurements, we select $N_{data}=375$ random points in the interior of the domain $\Omega$.  It is remarked that the points are selected randomly and $N_{data}$ is the total number of selected measurement points. We consider the following loss function consisting of the discretized squared residual of the equation formulated based on the preconditioned linear system of Equation~\ref{eq:precond_system}, a term for the known values at the measurement points and a regularization term:
\begin{equation}\label{eq:loss_gyroid}
\mathcal{L}_h({\bf{u}}_h, E) = \lambda_{{PDE}} \left(\sum_{\Omega}{\bf{D}}(E)({{\mu}(E}){\bf{A}}^{(1)}_h + {{\lambda}(E}){\bf{A}}^{(2)}_h){\bf{D}}(E)\tilde{\bf{u}}_h - {\bf{D}}(E){\bf{f}}_h)^2\right) + \frac{\lambda_{data}}{N_{data}} \sum_{i=1}^{\mathcal{N}_h} (\chi_i({\bf{D}}(E)\tilde{\bf{u}}_{h,i} - U_i))^2 +{\lambda_{reg}}(E - E_0)^2. 
\end{equation}
Similar to the previous examples, the submatrices ${\bf{A}}^{(1)}_h$ and ${\bf{A}}^{(2)}_h$ are the discretized stiffness operators corresponding to the first and second term of Equation~\ref{eq27a}. In addition, the preconditioner ${\bf{D}}$ is constructed as in Equation~\ref{eq:precond_matrix}. It becomes clear from Equation~\ref{eq:precond_matrix} that the latter depends on the unknown Young's modulus $E$ and is therefore updated at every step of the optimization process. We remark that gradients are computed with respect to $\tilde{\bf{u}}_h$ during the optimization process, while the solution is reconstructed following Equation~\ref{eq:precond_system} as ${\bf{u}}_h = {\bf{D}}\tilde{\bf{u}}_h$. Similar to the previous example, $\lambda_{PDE}$ and $\lambda_{reg}$ are positive constants to scale the PDE and regularization term, respectively. The regularization term is employed to pick material properties that are closer to the initial guess $E_0$ for the Young's modulus. It is noted that ghost degrees of freedom associated to cut elements are not considered. Although they can contribute to the solution discretization if their basis functions have support on active elements, their physical location is outside the domain of interest and actual measurements can only be obtained within the physical domain.

Next, we solve the inverse problem using the LBFGS optimizer with a learning rate of $1$ over 200 epochs. Each step of the optimizer carries out up to 20 internal iterations with a strong Wolfe line search. For this example, we scale the terms in the loss function of Equation~\ref{eq:loss_gyroid} as $\lambda_{PDE}=10^3$, $\lambda_{data}=1$ and $\lambda_{reg}=10^{-5}$.
We set the initial guess for the Young's modulus as $E_0=0.2$ and for the solution as zero. Note that similar to the previous examples we also constrain the Young's modulus to be non-negative during the optimization process. We generate the measurements using a numerical reference solution and impose them in a similar manner to the previous example, while we apply noise with $\sigma=0.01$. The CPU time to assemble and solve the inverse problem with the above setup is 85 seconds. The results of the error analysis are shown in Figure~\ref{fig:error_elastic}. The latter shows the RMS error of the reconstructed displacement solution ${\bf{u}}_h$ and Young's modulus $E$ with respect to the reference solution and target Young's modulus of $E=1$. The results indicate an accuracy of the order $10^{-3}$ for both the solution field and the material parameter. The total loss reaches values of $10^{-5}$ and is dominated by the contribution of the noisy measurements. The obtained reconstructed solution is illustrated in Figure~\ref{fig:elastic_plots} and compared with the reference solution for the displacement magnitude. The results are visualized by constructing a reparametrization mesh and interpolating the solution.

\begin{figure}[!h]
	%     \centering
	\begin{subfigure}[b]{0.49\textwidth}
		\centering
		\includegraphics[width=\textwidth]{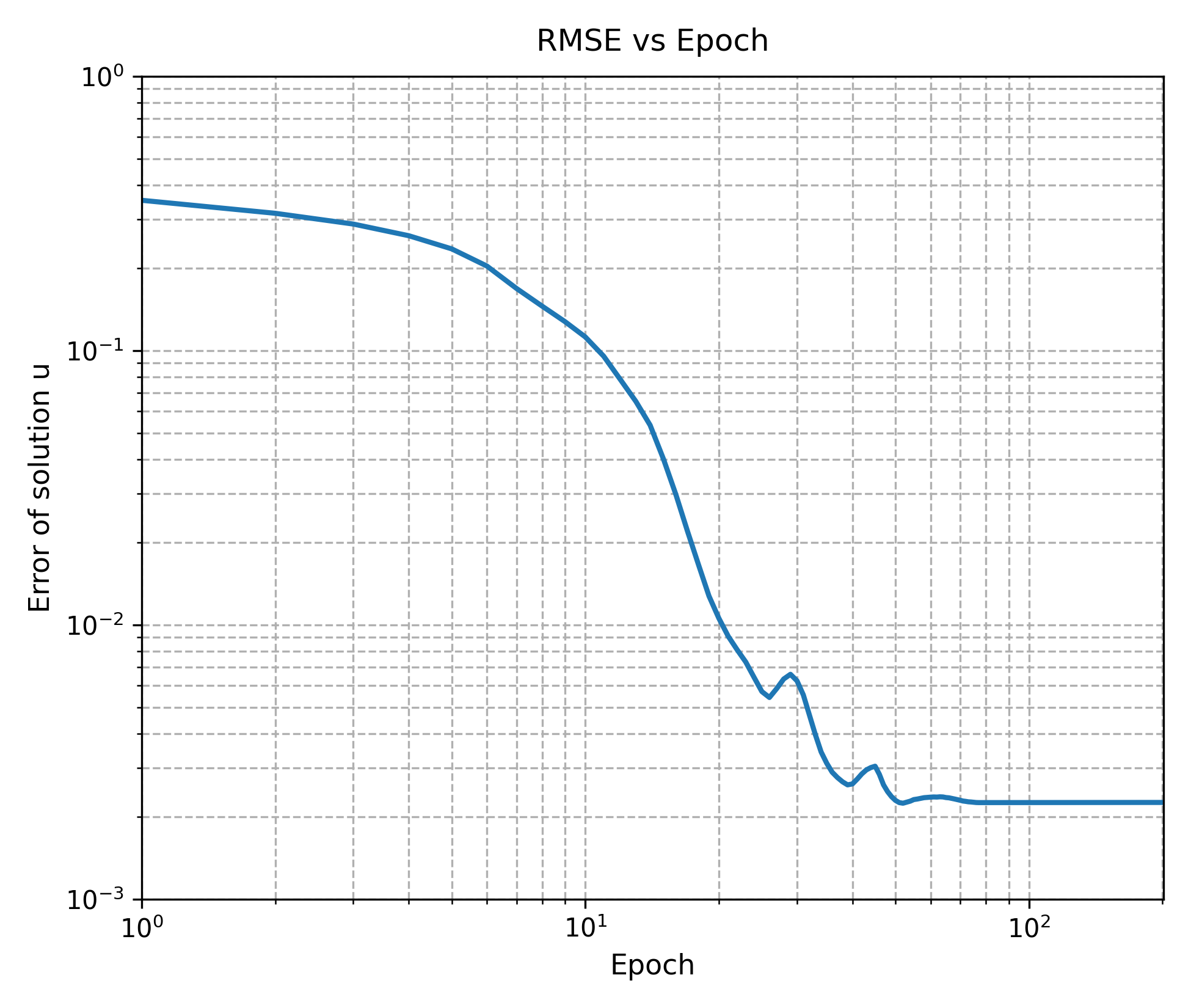}
		\caption{Error analysis solution}
		\label{fig:u_gyroid}
	\end{subfigure}
	%     \hfill
	\begin{subfigure}[b]{0.49\textwidth}
		\centering
		\includegraphics[width=\textwidth]{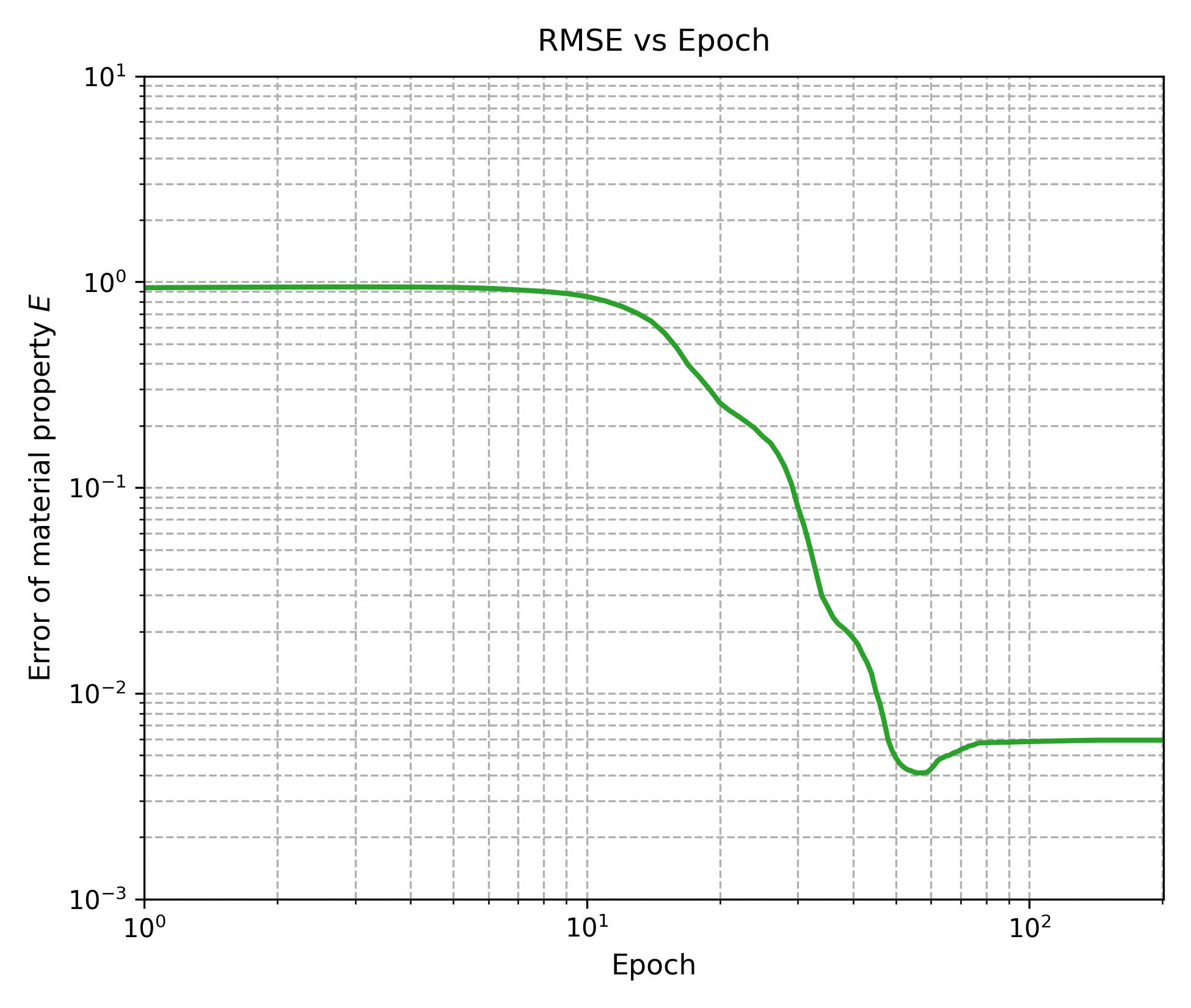}
		\caption{Error analysis Young's modulus}
		\label{fig:E_gyroid}
	\end{subfigure}
	\caption{Example 3.2.2: RMS error decay vs.\ number of epochs for the solution of the inverse problem using ODIL with LBFGS.}
	\label{fig:error_gyroid}
\end{figure}

\begin{figure}[!h]
	\centering
	\includegraphics[width=1.0\textwidth]{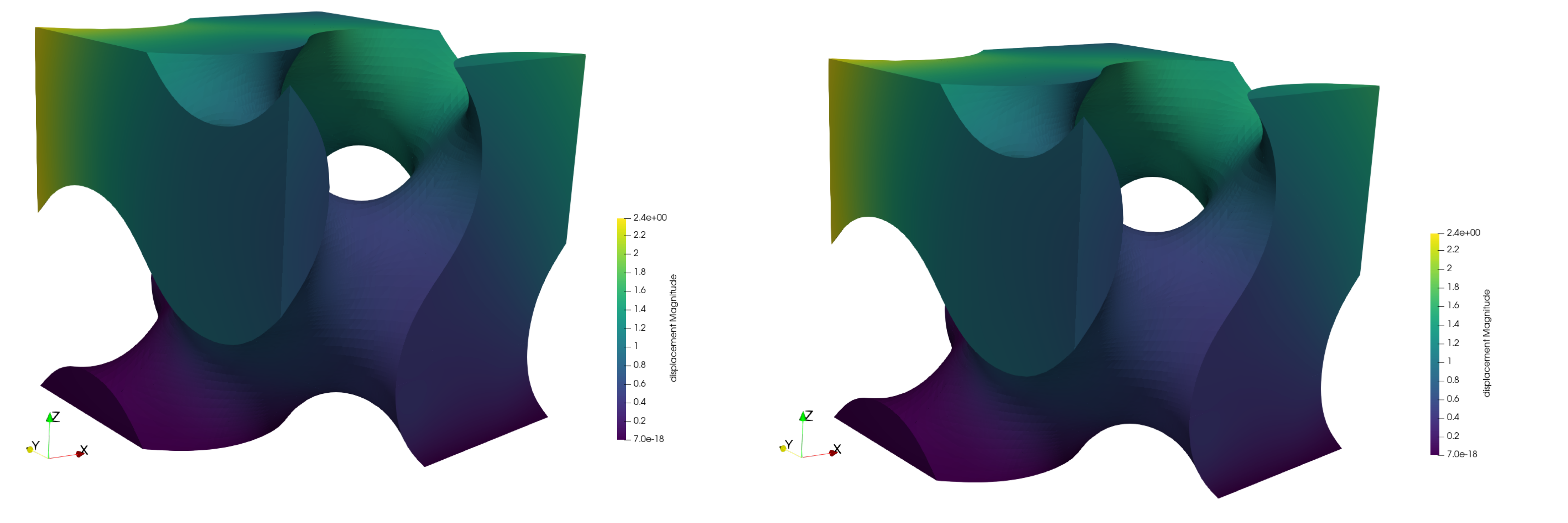} \\
	\caption{Example 3.2.2: Comparison of reference (left) and reconstructed solution computed with ODIL (right).}\label{fig:gyroid_plots}
\end{figure}

\section{Conclusion}
\label{sec4}
In this work we present a framework for solving inverse problems on high-order spline and finite element discretizations based on the optimization of a discrete loss. The problems of interest are formulated on boundary-fitted discretizations, i.e. spline multi-patches, as well as immersed domains. Following the idea of ODIL, we handle inverse problems by first discretizing the PDE and then formulating a loss function based on the discrete residual. An additional term in the loss function accounts for data obtained from measurements. This allows to infer simultaneously unknown fields and parameters in a fast and accurate manner. Moreover, we extend the multigrid decomposition in \cite{Karnakov2023} to high-order discretizations and problems with discrete spline fields. This allows to accelerate the convergence of gradient-based optimizers.

We have investigated numerically the performance of the framework for several examples using the Poisson and linear elasticity problems. For this purpose, we considered 2D geometries discretized by splines including a multi-patch geometry with conforming interfaces. In order to investigate the potential of the framework to handle complex immersed domains, we considered a 3D problem discretized with finite elements by exploiting existing algorithms for the computation of integrals based on high-order quadrature. We observed that the framework allows to accurately reconstruct unknown fields and parameters from noisy measurements with low computational cost. 

From the discretization point of view, considering non-conforming meshes within the ODIL framework would be an interesting aspect of future work. Moreover, the multigrid decomposition for non-conforming and immersed geometries is still an open issue that could be handled in the future and bears connections to existing multigrid techniques  \cite{Takacs2020,Deprenter2020}. In addition, the extension to nonlinear problems and complex constitutive models with high number of material parameters is a further topic of interest. The integration of experimental data in the present framework would allow to handle realistic experimental mechanics scenarios in the future.

\section{Acknowledgements}
This work was supported by the Federal Ministry of Education and Research (BMBF) and the Ministry of Culture and Science of the German State of North Rhine-Westphalia (MKW) under the Excellence Strategy of the Federal Government and the Länder as well as the German Research Foundation (DFG) under Grant No. 495926269. We thank Viral Chheda and Yusuf Değirmenci (RWTH Aachen) for providing the implementation of the linear elasticity solvers.

\bibliography{bibliography}% common bib file
%\begin{thebibliography}{00}


%\bibitem[Lamport(1994)]{lamport94}
%  \textit{\LaTeX: a document preparation system},
%  Addison Wesley, Massachusetts,

%\end{thebibliography}
\end{document}